\documentclass[11pt,reqno]{amsart}

\usepackage{amsmath,amssymb}
\usepackage[letterpaper,margin=1.12in,top=.94in,bottom=.98in,
            headheight=13pt,headsep=15pt,footskip=21pt]{geometry}
\usepackage[final]{microtype}
\usepackage[hidelinks]{hyperref}

\newtheorem{theorem}{Theorem}[section]
\newtheorem{corollary}[theorem]{Corollary}
\newtheorem{proposition}[theorem]{Proposition}
\newtheorem{lemma}[theorem]{Lemma}
\theoremstyle{definition}
\newtheorem{example}[theorem]{Example}
\theoremstyle{remark}
\newtheorem{remark}[theorem]{Remark}

\newcommand{\depthof}{\operatorname{depth}}
\newcommand{\pd}{\operatorname{pd}}
\newcommand{\dstab}{\operatorname{dstab}}
\newcommand{\Ind}{\operatorname{Ind}}
\newcommand{\lk}{\operatorname{lk}}
\newcommand{\match}{\nu}
\newcommand{\dc}{\mathcal D}
\newcommand{\Ku}{\mathcal K}
\newcommand{\HH}{\widetilde H}
\newcommand{\ZZ}{\mathbb Z}
\newcommand{\NN}{\mathbb Z_{\geq 0}}
\newcommand{\one}{\mathbf 1}
\newcommand{\m}{\mathfrak m}
\numberwithin{equation}{section}

\title[Depth formulas and monotonicity for edge ideal powers]
      {Depth formulas and monotonicity for powers of edge and complementary edge ideals}
\author{Zexin Wang}
\author{Dancheng Lu}
\thanks{Both authors: School of Mathematical Sciences, Soochow University, 215006 Suzhou, PR China.}
\thanks{Zexin Wang: \href{mailto:zexinwang6@outlook.com}{\nolinkurl{zexinwang6@outlook.com}}.
Dancheng Lu: \href{mailto:ludancheng@suda.edu.cn}{\nolinkurl{ludancheng@suda.edu.cn}}.}
\hypersetup{pdfauthor={Zexin Wang and Dancheng Lu},pdftitle={Depth formulas and monotonicity for powers of edge and complementary edge ideals}}

\begin{document}

\begin{abstract}
For the edge ideal \(I(G)\) of a finite simple graph \(G\) over any
field \(\Bbbk\), we prove that \(s\mapsto\depthof S_G/I(G)^s\) is nonincreasing,
answering a long-standing question. Our formula expresses this depth in
terms of first-power depths of induced subgraphs, counts of bipartite
components, and \(\mu\)-numbers defined by minimum \(T\)-joins. Both the
formula and monotonicity extend to ideals generated by quadratic
monomials, including squares. For edge ideals, we recover the theorem
of Mart\'inez-Bernal, Morey, and Villarreal that the sets of associated primes
of the successive quotients form an ascending chain. Expressing the
stability index in terms of generalized ear decompositions recovers the
formula of Lam, N.\,V.~Trung, and T.\,N.~Trung. For every nonempty
graph, the depth-zero case recovers Lam and N.\,V.~Trung's criterion
for the homogeneous maximal ideal to be associated to \(S_G/I(G)^s\).
For a nonzero proper complementary edge ideal \(C(G)\), we express
\(\depthof S_G/C(G)^q\) as the maximum of three affine functions of \(q\)
and determine its index of depth stability. Both proofs use a
nonvanishing criterion for the reduced homology of secant complexes.
We also show that the depth drop between consecutive powers can be
arbitrarily large for edge ideals of fully whiskered even cycles.
\end{abstract}

\maketitle
\enlargethispage{3pt}

\section{Introduction}

In 1979, Brodmann \cite{Brodmann} proved that for every homogeneous
ideal \(I\) in a polynomial ring \(S\), the \emph{depth function}
\(s\mapsto\depthof S/I^s\) is eventually constant. In 2005, Herzog and
Hibi \cite{HH} asked which sequences can occur as depth functions and
conjectured that every eventually constant sequence of nonnegative
integers occurs. H\`a, Nguyen, N.\,V.~Trung, and T.\,N.~Trung
\cite{HNTT} proved this conjecture in 2021, showing that every such
sequence can be realized by a monomial ideal.

In the same 2005 paper, Herzog and Hibi \cite[Section~4]{HH} observed
that if \(I\) is a squarefree monomial ideal, then
\(\depthof S/I^s\leq\depthof S/I\) for every \(s\geq1\). They asked
whether the depth function is nonincreasing. Bandari, Herzog, and Hibi
\cite{BHH} expressed their expectation of an affirmative answer in 2014.
That same year, Kaiser, Stehl\'ik, and \v Skrekovski \cite{Kaiser}
gave a counterexample.

In 2015, Herzog, Hibi, and Qureshi \cite[Introduction]{HHQ} expected
the depth function to be nonincreasing for edge ideals of graphs, that
is, for ideals generated by squarefree monomials of degree two. They
cited the persistence of associated primes as evidence for this expectation.
In 2019, Caviglia et al.\ proved monotonicity for graphs with a leaf
\cite[Theorem~5.1]{CHHKTT} and singled out the case of arbitrary graphs
as an open question \cite[pp.~3, 13]{CHHKTT}.
In 2024, Hien, Lam, and N.\,V.~Trung \cite[p.~39]{HLT} noted that
the question was still open. For connected nonbipartite graphs, they
studied how the depth behaves once it reaches one.

Throughout the paper, \(\Bbbk\) denotes an arbitrary field.
Let \(G\) be a finite \emph{simple graph}, possibly with isolated vertices.
Write \(V(G)\) and \(E(G)\) for its vertex and edge sets, respectively,
and put \(n=|V(G)|\). Set \(S_G=\Bbbk[x_v:v\in V(G)]\) and,
for \(A\subseteq V(G)\), write \(x_A=\prod_{v\in A}x_v\). The \emph{edge ideal}
and the \emph{complementary edge ideal} of \(G\) are defined by
\[
 I(G)=(x_e:e\in E(G)),\qquad
 C(G)=(x_{V(G)\setminus e}:e\in E(G)),
\]
respectively. In the literature \(C(G)\) is also denoted by \(I_c(G)\).

We first consider \(d_s(G)=\depthof S_G/I(G)^s\).
For every graph, the persistence theorem of Mart\'inez-Bernal, Morey,
and Villarreal \cite[Theorem~2.15]{MBMV} gives one case of the expected inequality.
If \(d_s(G)=0\), then the homogeneous maximal ideal is associated to
\(S_G/I(G)^s\) and hence to \(S_G/I(G)^{s+1}\), so \(d_{s+1}(G)=0\).
For connected nonbipartite graphs, Hien, Lam, and N.\,V.~Trung
\cite{HLT} showed that \(d_1(G)=1\) implies \(d_2(G)=0\) and that
\(d_2(G)=1\) implies \(d_5(G)=0\).

Kimura, Terai, and Yassemi \cite[Corollary~5.3]{KTY} proved monotonicity
at every exponent for unmixed or sequentially Cohen--Macaulay bipartite
graphs.
Explicit depth functions were also known for Cohen--Macaulay trees,
cycles, and starlike trees \cite{NTV,MinhTV}. For arbitrary graphs,
T.\,N.~Trung \cite{TrungStability} determined the stable depth, and
Lam, N.\,V.~Trung, and T.\,N.~Trung \cite{LTT} determined the index
of depth stability.

In Theorem~\ref{thm:edge} we give a formula for the entire depth
function \(s\mapsto d_s(G)\) in terms of graph invariants and the
first-power depths \(d_1(H)\) of certain induced subgraphs \(H\) of \(G\).

Let \(c(G)\) denote the number of connected components of \(G\) and
\(b(G)\) the number of those components that are bipartite.
Each isolated vertex contributes one to both counts. For a vertex set
\(U\) let \(G[U]\) be the \emph{induced subgraph}, \(N_G(U)\) the set of
vertices adjacent to some vertex of \(U\), and
\(R_U=G-N_G[U]\), where \(N_G[U]=U\cup N_G(U)\).

For \(J\subseteq E(G)\), let \(\deg_J(x)\) denote the number of edges of \(J\)
incident with \(x\), and set \(V_o(J)=\{x\in V(G)\mid \deg_J(x)\text{ is odd}\}\).
We call \(J\) a \emph{minimum join} if \(|J|\leq |F|\) for every
\(F\subseteq E(G)\) with \(V_o(F)=V_o(J)\).
The \emph{\(\mu\)-number} of \(G\), denoted by \(\mu(G)\), is the maximum
cardinality of a minimum join of \(G\).
If \(G_1,\ldots,G_c\) are the connected components of \(G\), then
\(\mu(G)=\sum_{i=1}^c\mu(G_i)\) (see Section~\ref{subsec:matchings}).
Set
\(d_s(\varnothing)=b(\varnothing)=c(\varnothing)=\mu(\varnothing)=0\).

With these notions, we can state our first theorem, which we prove in
Section~\ref{sec:all-degrees}.

\begin{theorem}\label{thm:edge}
For every finite simple graph \(G\) and every \(s\geq1\),
\begin{equation}\label{eq:edge-depth}
 \depthof S_G/I(G)^s
 =\min\left\{
 b(G[U])+d_1(R_U)\;\middle|\;
 \begin{gathered}
 \varnothing\subseteq U\subseteq V(G),\quad \mu(G[U])\leq s-1,\\
 G[U]\text{ has no isolated vertices}
 \end{gathered}
 \right\}.
\end{equation}
\end{theorem}

We now give some consequences of Theorem~\ref{thm:edge}.
Call \(U\subseteq V(G)\) \emph{admissible at \(s\)} if \(G[U]\) has no
isolated vertices and \(\mu(G[U])\leq s-1\). Every set admissible
at \(s\) remains admissible at \(s+1\), with the same contribution to
the minimum in \eqref{eq:edge-depth}.

\begin{corollary}\label{cor:monotonicity}
For every finite simple graph \(G\), one has
\(d_{s+1}(G)\leq d_s(G)\) for all \(s\geq1\).
\end{corollary}

Corollary~\ref{cor:monotonicity} confirms the long-standing expectation
of Herzog, Hibi, and Qureshi \cite[Introduction]{HHQ}.
Conversely, one may ask whether every nonincreasing sequence of
nonnegative integers can be realized as the depth sequence of an edge
ideal. However, Remark~\ref{rem:initial-depth-one} shows that the
sequence \((1,1,0,0,\ldots)\) cannot occur.

Theorem~\ref{thm:quadratic-depth}
in Section~\ref{subsec:quadratics} extends the depth formula and its
monotonicity consequence to every ideal generated by quadratic monomials,
including those with square generators.

Since \(d_s(G)\) is nonincreasing, it reaches its eventual value (the
\emph{stable depth}) at the first exponent at which it attains its minimum.
For a homogeneous ideal \(L\) in a polynomial ring \(S\), the
\emph{index of depth stability} \(\dstab L\) is the least \(t\geq1\) such that
\(\depthof S/L^s=\depthof S/L^t\) for all \(s\geq t\).

We collect three further consequences of Theorem~\ref{thm:edge} in the
following corollary. We prove parts~\textup{(i)} and~\textup{(ii)} in
Section~\ref{sec:depth-stability} and part~\textup{(iii)} in
Section~\ref{sec:ass-persistence}.

\begin{corollary}\label{cor:edge-consequences}
For every finite simple graph \(G\), the following hold.
\begin{itemize}
\item[\textup{(i)}] \(\displaystyle\lim_{s\to\infty}d_s(G)=\min_{s\geq1}d_s(G)=b(G)\).
\item[\textup{(ii)}] The index of depth stability is given by
\begin{equation}\label{eq:edge-dstab}
 \dstab I(G)
 =1+\min\left\{\mu(G[U])\;\middle|\;
 \begin{gathered}
 U\subseteq V(G),\quad b(G[U])+d_1(R_U)=b(G),\\
 G[U]\text{ has no isolated vertices}
 \end{gathered}\right\}.
\end{equation}
\item[\textup{(iii)}] For every \(s\geq1\),
\[
 \operatorname{Ass}_{S_G}(S_G/I(G)^s)
 \subseteq \operatorname{Ass}_{S_G}(S_G/I(G)^{s+1}).
\]
\end{itemize}
\end{corollary}

Part~\textup{(i)} recovers T.\,N.~Trung's formula for the stable depth
\cite[Theorem~4.4]{TrungStability}. In part~\textup{(ii)}, we obtain
a minimum-join formula for \(\dstab I(G)\). Expressing the \(\mu\)-number of each
component of \(G[U]\) in terms of generalized ear decompositions yields
the stability index formula of Lam, N.\,V.~Trung, and T.\,N.~Trung
\cite[Theorems~4.1, 5.1, and~5.3]{LTT}. For nonempty \(G\), the
depth-zero case of Theorem~\ref{thm:edge} also gives Lam and
N.\,V.~Trung's criterion for the homogeneous maximal ideal to be
associated to \(S_G/I(G)^s\) \cite[Theorem~3.6]{LT}. In
part~\textup{(iii)}, we combine Corollary~\ref{cor:monotonicity} with
monomial localization to recover the theorem of Mart\'inez-Bernal, Morey,
and Villarreal on persistence of associated primes \cite[Theorem~2.15]{MBMV}.

For example, let \(G=C_3\). At \(s=1\) the only admissible set is
\(U=\varnothing\), and \(d_1(C_3)=1\) since the independence complex
consists of three isolated vertices. For \(s=2\), the set \(U=V(C_3)\)
becomes admissible since \(\mu(C_3)=1\). Indeed, the minimum joins
of \(C_3\) are the empty set and the three single-edge sets. Its contribution to the minimum
is zero, since \(C_3\) is nonbipartite and \(R_U=\varnothing\). Thus
\(d_s(C_3)=0\) for every \(s\geq2\), and \(\dstab I(C_3)=2\).

We now turn to complementary edge ideals \cite{HQSM,FMComp}.
Ficarra and Moradi proved that the depth function of \(C(G)\) is
nonincreasing and independent of the field
\cite[Theorem~4.1 and Corollary~4.7]{FMComp}. They also determined its
eventual value and bounded the stability index \cite[Theorem~4.1]{FMRees}.
Lu, Wang, and Zhu computed the projective dimension of \(C(G)^q\) for
trees and cycles. For a connected graph on \(n\) vertices, they proved
that the projective dimension increases strictly as long as it is below
\(n-2\). For a connected nonbipartite graph, they asked whether it must
increase to \(n-1\) at the next power once it reaches \(n-2\)
\cite[Section~4, after Proposition~4.10]{LWZ}. Our second theorem,
proved in Section~\ref{sec:complementary}, expresses the depth as the
maximum of three affine functions of the exponent and determines when
it stabilizes.

\begin{theorem}\label{thm:complementary}
Let \(G\) be a finite simple graph on \(n\geq3\) vertices with at least
one edge. For every \(q\geq1\),
\begin{equation}\label{eq:comp-depth}
 \depthof S_G/C(G)^q
 =\max\bigl\{n-1-2q,\ \mu(G)+c(G)-1-q,\ b(G)\bigr\}.
\end{equation}
The index of depth stability is
\begin{equation}\label{eq:comp-dstab}
 \dstab C(G)=\max\{1,\ \mu(G)+c(G)-b(G)-1\}.
\end{equation}
\end{theorem}

For connected nonbipartite \(G\), Theorem~\ref{thm:complementary} gives
an affirmative answer to the question of Lu, Wang, and Zhu, since
\(\pd C(G)^q=n-2\) implies \(\pd C(G)^{q+1}=n-1\).

In \eqref{eq:edge-depth}, the ground field enters only through the
first-power depths \(d_1(R_U)\). Formula~\eqref{eq:comp-depth} shows
that the four graph invariants \(n\), \(c(G)\), \(b(G)\), and \(\mu(G)\)
determine the entire depth function of \(C(G)\) over every field.
By \eqref{eq:comp-depth}, the depth drops by two at each of the first
\(r\) steps and by one at each of the next \(t\) steps, and is constant
thereafter, for some \(r,t\geq 0\). For edge ideals, a single drop
can be arbitrarily large, even for fully whiskered even cycles
(Section~\ref{sec:whiskering}). The cases excluded from the theorem are
immediate. If \(G\) is edgeless, both ideals are zero, and if \(G=K_2\),
the complementary edge ideal is the unit ideal.

We now explain the main ideas behind the proofs of the two depth formulas.
For the edge ideal, we use Takayama's formula to find the least index in
which the local cohomology of \(S_G/I(G)^s\) is nonzero. A monomial
\(x^{\mathbf a}\) belongs to \(I(G)^s\) precisely when replacing each
vertex \(v\) by \(a_v\) copies gives a graph with a matching of size \(s\).
After localization, this matching condition describes the faces of the
degree complexes in Takayama's formula. By Alexander duality, a nonvanishing criterion for the homology of
secant complexes then gives the lower bound in \eqref{eq:edge-depth}.
For the reverse inequality, fix a nonempty admissible set \(U\).
For each component \(Q\) of \(G[U]\), Lemma~\ref{lem:parallel} gives
a positive parallelization with matching number \(\mu(Q)\) that is
matching-covered if \(Q\) is bipartite and factor-critical otherwise.
Since \(\mu(G[U])\leq s-1\), we can raise the total matching number to
\(s-1\) by repeatedly duplicating the endpoints of a fixed edge of
\(G[U]\), preserving these matching properties at each step.
By Lemma~\ref{lem:realization}, a nonzero link homology group of the
independence complex of \(R_U\) gives one in the degree complex, one
degree higher for each bipartite component of \(G[U]\). Takayama's formula
therefore gives nonzero local cohomology in degree \(b(G[U])+d_1(R_U)\).

For the complementary edge ideal, first suppose that \(G\) is connected
with at least one edge. In multidegree \(q\one\), the upper Koszul
complex of \(C(G)^q\) is \(\Sigma_q(G)\). In the other multidegrees
that can support a Betti number, the upper Koszul complexes are links
in secant complexes of positive parallelizations of \(G\)
(Lemma~\ref{lem:secant-koszul}). Lemma~\ref{lem:replication} relates
the multigraded Betti numbers of \(C(G)^q\) to the diagonal Betti numbers
of \(C(P)^q\) as \(P\) ranges over these parallelizations. The secant
homology criterion then determines \(\pd C(G)^q\). In the general case,
we remove the isolated vertices and use the product formula of
Proposition~\ref{prop:components} for the remaining components.
The Auslander--Buchsbaum formula gives the depth of the quotient.

The paper is organized as follows.
Section~\ref{sec:preliminaries} collects the preliminaries. In
Section~\ref{sec:secants} we prove the secant homology criterion
(Theorem~\ref{thm:secant}) and describe the positive parallelizations
used in the proofs of both depth formulas. By Corollary~\ref{cor:odd-beginning},
every connected nonbipartite graph has a generalized ear decomposition
that starts with an odd cycle and minimizes the number of even ears.
Section~\ref{sec:all-degrees} proves Theorem~\ref{thm:edge} and the
persistence of nonvanishing local cohomology in the degree where depth
is attained (Corollary~\ref{cor:depth-persistence}).
In Section~\ref{sec:applications} we apply the edge ideal formula to
depth stability, associated primes, quadratic monomial ideals, and fully
whiskered graphs.
Section~\ref{sec:complementary} proves Theorem~\ref{thm:complementary}
and Corollary~\ref{cor:transfer}.

\section{Preliminaries}\label{sec:preliminaries}

In this section, we recall the graph-theoretic and homological tools used to study powers of monomial ideals. On the graph side,
we record how vertex duplication affects \(T\)-joins. For a connected
graph \(Q\), we recall Frank's formula relating \(\mu(Q)\) to the minimum
number of even ears in a generalized ear decomposition of \(Q\).
On the algebra side,
we fix our homology conventions and recall the degree complexes that
compute local cohomology and the upper Koszul complexes that compute
multigraded Betti numbers.
Throughout the paper, \(G\) and \(Q\) denote finite simple graphs, possibly disconnected.

\subsection{Matchings and parallelizations}\label{subsec:matchings}
Write \(\match(Q)\) for the \emph{matching number} of \(Q\), and \(Q-T\)
for the induced subgraph obtained by deleting \(T\subseteq V(Q)\).
Recall from the introduction that, for \(J\subseteq E(Q)\), \(V_o(J)\)
is the set of vertices \(x\) for which \(\deg_J(x)\) is odd.
Given \(T\subseteq V(Q)\), we call \(J\) a \emph{\(T\)-join} if \(V_o(J)=T\).
The set \(T\) may be empty. An edge set \(J\) is a \(\varnothing\)-join
if and only if \(\deg_J(x)\) is even for every \(x\in V(Q)\).
With this terminology, \(J\) is a minimum join if and only if it has
minimum cardinality among all \(V_o(J)\)-joins.

\begin{lemma}\label{lem:t-join-existence}
Let \(Q\) be a finite graph and let \(T\subseteq V(Q)\). Then \(Q\) has a
\(T\)-join if and only if \(|T\cap V(C)|\) is even for every connected
component \(C\) of \(Q\).
\end{lemma}

\begin{proof}
If \(J\) is a \(T\)-join, then for each component \(C\) the degree sum
\(\sum_{x\in V(C)}\deg_J(x)=2|J\cap E(C)|\) is even. Its odd summands
are indexed by \(T\cap V(C)\), so this set has even cardinality.

Conversely, suppose that \(|T\cap V(C)|\) is even for every component
\(C\). In each \(C\), partition \(T\cap V(C)\) into pairs in any way.
Since \(C\) is connected, we may choose any path in \(C\) joining the
two vertices of each pair. Let \(P_1,\ldots,P_r\) be the resulting paths
and let \(J\) be the symmetric difference of their edge sets. For each edge \(e\),
let \(m(e)\) be the number of chosen paths containing \(e\). By the
definition of symmetric difference, \(e\in J\) if and only if
\(m(e)\) is odd. When \(T=\varnothing\), this gives
\(J=\varnothing\).

Fix \(x\in V(Q)\). Counting the edges incident with \(x\) modulo two gives
\[
 \deg_J(x)\equiv \sum_{\substack{e\in E(Q)\\ x\in e}}m(e)\pmod 2.
\]
A path contributes one to the sum if \(x\) is an endpoint, two if \(x\)
is an internal vertex, and zero otherwise. Hence \(\deg_J(x)\) has the
same parity as the number of chosen paths with endpoint \(x\). By the
pairing, this number is one for \(x\in T\) and zero for \(x\notin T\).
Thus \(V_o(J)=T\), so \(J\) is a \(T\)-join.
\end{proof}

Let \(Q_1,\ldots,Q_c\) be the connected components of \(Q\), and put
\(J_i=J\cap E(Q_i)\) for \(J\subseteq E(Q)\).
Since \(V_o(J_i)=V_o(J)\cap V(Q_i)\), \(J\) is a minimum join of \(Q\)
if and only if each \(J_i\) is a minimum join of \(Q_i\).
The \(J_i\) can be chosen independently, so maximizing
\(|J|=\sum_{i=1}^c|J_i|\) gives \(\mu(Q)=\sum_{i=1}^c\mu(Q_i)\).

Every matching in \(Q\) is a minimum join, so \(\match(Q)\leq\mu(Q)\).
Indeed, if \(M\) is a matching and \(V_o(F)=V_o(M)\), then the edges of
\(F\) must cover all \(2|M|\) endpoints of \(M\), so \(|F|\geq |M|\).

For \(\mathbf a\in\NN^{V(Q)}\), the \emph{parallelization} \(Q^{\mathbf a}\)
replaces each vertex \(v\) by \(a_v\) independent copies. Each edge
of \(Q\) gives all the edges between the corresponding sets of copies.
When \(a_v=0\), the label \(v\) is absent. A parallelization is
\emph{positive} if \(a_v\geq1\) for every \(v\in V(Q)\). In a positive parallelization,
each component with at least one edge remains connected and retains its
bipartite or nonbipartite type. Copies of an isolated vertex are isolated.

Write \(\one\) for the all-ones vector. The following lemma shows that the \(\mu\)-number
of a positive parallelization is nondecreasing in the vertex multiplicities.

\begin{lemma}\label{lem:mu-parallelization}
Let \(Q\) be a finite simple graph and let
\(\mathbf a,\mathbf a'\in\NN^{V(Q)}\) satisfy
\(\one\leq\mathbf a\leq\mathbf a'\) coordinatewise. Then
\begin{equation}\label{eq:projection}
 \mu(Q)\leq\mu(Q^{\mathbf a})\leq\mu(Q^{\mathbf a'}).
\end{equation}
\end{lemma}

\begin{proof}
Fix \(T\subseteq V(Q)\) for which a \(T\)-join exists in \(Q\).
Choose one copy of each vertex of \(T\) in \(Q^{\mathbf a}\), and let
\(\widehat T\) be the set of chosen copies. Since the parallelization is
positive, \(\widehat T\) meets each component in an even number of
vertices. By Lemma~\ref{lem:t-join-existence}, a \(\widehat T\)-join
exists. Project a minimum \(\widehat T\)-join to \(Q\) and retain
the edges of odd multiplicity. At each vertex \(v\) the resulting
degree has the same parity as the sum of the degrees at its copies.
Thus the retained edges form a \(T\)-join of at most the same size.
Maximizing over \(T\) gives the first inequality.

For the second inequality, partition the \(a'_v\) copies of each
vertex \(v\) into \(a_v\) nonempty groups. This realizes
\(Q^{\mathbf a'}\) as a positive parallelization of \(Q^{\mathbf a}\),
so the first inequality applies again.
\end{proof}

The positive parallelizations in Lemma~\ref{lem:parallel} are either
factor-critical or matching-covered. A graph is \emph{factor-critical} if deleting any
one vertex leaves a perfect matching. A connected graph with at least one edge is
\emph{matching-covered} if every edge belongs to a perfect matching.
For a connected bipartite graph with at least one edge, this is equivalent
to the existence of a perfect matching after deleting any one
vertex from each side \cite[Theorem~4.1.1]{LovaszPlummer}.

\subsection{Generalized ear decompositions}
For a connected graph \(Q\), we compute \(\mu(Q)\) using the following
notion of Lam and Trung \cite[Definition~2.9 and the discussion following it]{LT}.
Write an \emph{ear} as a walk \(P=(v_0,\ldots,v_\ell)\) of length
\(\ell\geq1\) in which the vertices are distinct except that \(v_0=v_\ell\)
is allowed. Its endpoints are \(v_0\) and \(v_\ell\), and its internal
vertices are \(v_1,\ldots,v_{\ell-1}\). An \emph{open ear} has distinct
endpoints and is a simple path. A \emph{closed ear} starts and ends at
the same vertex. It is either a simple cycle with a specified starting
vertex or a walk \((u,v,u)\) of length two along a single edge.

Suppose that \(Q\) has at least one edge. A \emph{generalized ear
decomposition} of \(Q\) is a sequence of ears \(P_1,\ldots,P_t\) with
the following properties.
\begin{itemize}
\item[\textup{(i)}] The first ear \(P_1\) is closed.
\item[\textup{(ii)}] For \(i>1\), each endpoint of \(P_i\) belongs to an
earlier ear, and every internal vertex of \(P_i\) appears for the
first time in \(P_i\).
\item[\textup{(iii)}] Every vertex of \(Q\) belongs to some ear.
\end{itemize}
For example, let \(Q\) be a triangle \(abc\) with a leaf \(d\) adjacent
to \(c\). Then \(P_1=(a,b,c,a)\) and \(P_2=(c,d,c)\) form a generalized
ear decomposition \cite[Example~2.11]{LT}. The second ear meets the
first only at its endpoint \(c\). Its internal vertex \(d\) is new, and
its length is two because it traverses \(cd\) twice.

Let \(\varphi(Q)\) be the least number of even-length ears in such a
decomposition, counting \(P_1\) if its length is even. Lam,
N.\,V.~Trung, and T.\,N.~Trung \cite[Section~3]{LTT} require the
underlying edge sets of the ears to partition \(E(Q)\). To obtain such a
partition under our convention, discard any length-one ear whose edge
has already occurred and append each unused edge as a length-one ear.
These changes preserve the number of even ears, so both conventions
give the same \(\varphi(Q)\). For a singleton we use the empty
decomposition and set \(\varphi(Q)=0\).

Frank \cite{Frank} calls an edge set \(J\) a join if
\(2|J\cap E(C)|\leq |E(C)|\) for every cycle \(C\).
These are precisely the minimum joins defined above. Indeed, taking the
symmetric difference of \(J\) with \(E(C)\) preserves \(V_o(J)\) and
decreases \(|J|\) exactly when the inequality fails. Conversely, if
\(V_o(F)=V_o(J)\) and \(|F|<|J|\), the symmetric difference of \(J\) and
\(F\) decomposes into edge-disjoint cycles, at least one of which contains
more edges of \(J\) than of \(F\).

For \(D\subseteq E(Q)\), let \(Q/D\) denote the graph obtained by
contracting the edges in \(D\), discarding loops and identifying parallel
edges. With \(m=|V(Q)|\), Frank's formula for the \(\mu\)-number
(see also \cite[Chapter~29]{Schrijver}) and the contraction
characterization \cite[Lemma~1.1]{Szigeti} give
\begin{equation}\label{eq:frank}
  2\mu(Q)=m-1+\varphi(Q),\qquad
  \varphi(Q)=\min\bigl\{|D|\mid D\subseteq E(Q),\
                        Q/D\text{ is factor-critical}\bigr\}.
\end{equation}
The generalized ear formulation follows by doubling every edge.
The two copies of the same edge give the allowed two-edge ears.
On projection, repeated length-one ears can be discarded, and,
in the other direction, unused copies can be added as length-one
ears. Deleting pairs of parallel edges from a join preserves the
terminal set, so doubling preserves the minimum \(T\)-join sizes.
Doubling also preserves the minimum number of contractions. Indeed, a
minimum contraction set is a forest, and projecting such a forest to
\(Q\), or lifting it by choosing one copy of each edge, gives the same
simplified contraction.
A bipartite graph with at least one edge must start with an even ear.
Consequently, for every connected \(Q\) with at least one edge,
\begin{equation}\label{eq:order-bound}
  2\mu(Q)\geq m-1+b(Q).
\end{equation}

\subsection{Simplicial chains and Alexander duality}
Let \(\Gamma\) be a simplicial complex on a finite set \(W\).
We use augmented chains throughout. Thus \(\{\varnothing\}\) has
reduced homology \(\Bbbk\) in degree \(-1\), and the void complex has zero
chain groups. The oriented faces of \(\Gamma\) of size \(j+1\) span its
\(j\)-th chain group inside \(\bigwedge^{j+1}\Bbbk^W\). The boundary is
the derivation of exterior degree \(-1\) determined by \(\partial e_w=1\)
on the standard basis \((e_w)_{w\in W}\) of \(\Bbbk^W\).
We use the same model over \(\ZZ\) for integral chains.

The \emph{link} of \(F\) in \(\Gamma\) is
\(\lk_\Gamma F=\{A\subseteq W\setminus F:A\cup F\in\Gamma\}\),
which we take to be void if \(F\notin\Gamma\).
The \emph{combinatorial Alexander dual} on the same ground set is
\(\Gamma^*=\{A\subseteq W:W\setminus A\notin\Gamma\}\).
If \(|W|=m>0\), duality over a field gives
\[
  \dim_{\Bbbk}\HH_j(\Gamma;\Bbbk)
  =\dim_{\Bbbk}\HH_{m-j-3}(\Gamma^*;\Bbbk)
\]
with the augmented conventions above
\cite[Theorem~1.1]{BjornerTancer}.

\subsection{Degree complexes and multigraded Betti numbers}
We use degree complexes to compute the depth of \(S_G/I(G)^s\) and
upper Koszul complexes to compute the projective dimension of \(C(G)^q\).

For \(S=\Bbbk[x_v:v\in W]\), use the \(\ZZ^W\)-grading given by the
variables and write \(\m=(x_v:v\in W)\). For a multidegree
\(\mathbf a\in\ZZ^W\), write \(|\mathbf a|=\sum_{v\in W}a_v\).
Let \(\one_A\) be the
indicator vector of a subset \(A\subseteq W\), so that \(\one_W=\one\).
We use \(L^0=S\) for every ideal \(L\) of \(S\).
If \(L\) is a monomial ideal and \(\mathbf a\in\NN^W\), its \emph{degree complex}
\(\Delta_{\mathbf a}(L)\) consists of those \(X\subseteq W\)
for which \(x^{\mathbf a}\) lies outside the extension of \(L\) to
\(S[x_v^{-1}:v\in X]\).
Given \(\mathbf z\in\ZZ^W\), put \(F=\{v:z_v<0\}\) and
\(\mathbf a=(\max(z_v,0))_{v\in W}\). In the degree complex for
\(\mathbf z\), the variables with labels in \(F\) are already
inverted. The resulting complex on \(W\setminus F\) is
\(\lk_{\Delta_{\mathbf a}(L)}F\). Takayama's formula \cite[Lemma~2 and Theorem~1]{Takayama},
in the form given in \cite[p.~6]{CHHKTT}, yields
\begin{equation}\label{eq:takayama}
 \dim_{\Bbbk} H^i_{\m}(S/L)_{\mathbf z}
 =\dim_{\Bbbk}\HH_{i-|F|-1}(\lk_{\Delta_{\mathbf a}(L)}F;\Bbbk).
\end{equation}
Conversely, given \(\mathbf a\in\NN^W\) and \(F\subseteq W\) with
\(\mathbf a|_F=0\), take \(\mathbf z=\mathbf a-\one_F\). Its negative
support is \(F\) and its positive part is \(\mathbf a\). By
\eqref{eq:takayama}, nonzero homology of \(\lk_{\Delta_{\mathbf a}(L)}F\)
in degree \(h\) gives a nonzero component of
\(H^{|F|+h+1}_{\m}(S/L)\) in multidegree \(\mathbf z\).

For a fixed graph \(G\), write \(\Delta_{\mathbf a}(s)=\Delta_{\mathbf a}(I(G)^s)\)
for \(s\geq1\). Let \(\m_G\) denote the ideal of variables of \(S_G\).
Depth is the first nonvanishing local cohomology index. Thus
\cite[Proposition~2.5(i)]{CHHKTT}
\begin{equation}\label{eq:degree-depth}
 d_s(G)=\min\left\{
 |F|+h+1\;\middle|\;
 \begin{gathered}
 \mathbf a\in\NN^{V(G)},\quad F\in\Delta_{\mathbf a}(s),\quad
 \mathbf a|_F=0,\quad h\in\ZZ,\\
 \HH_h(\lk_{\Delta_{\mathbf a}(s)}F;\Bbbk)\ne0
 \end{gathered}
 \right\}.
\end{equation}
Write \(\mathcal L_s(G)=\{i:H^i_{\m_G}(S_G/I(G)^s)\ne0\}\)
and \(\Ind(G)\) for the \emph{independence complex}, with
\(\Ind(\varnothing)=\{\varnothing\}\). Since
\(S_H/I(H)=\Bbbk[\Ind(H)]\), Hochster's formula gives
\cite{Hochster}\cite[Corollary~1]{Takayama}
\begin{equation}\label{eq:first-power-support}
 i\in\mathcal L_1(H)
 \quad\Longleftrightarrow\quad
 \HH_{i-|F|-1}(\lk_{\Ind(H)}F;\Bbbk)\ne0
 \quad\text{for some }F\in\Ind(H).
\end{equation}

We turn to the multigraded Betti numbers. For a monomial ideal \(L\)
and \(\gamma\in\ZZ^W\), the \emph{upper Koszul complex} is \(\Ku_\gamma(L)=\{A\subseteq W:x^{\gamma-\one_A}\in L\}\).
Here a monomial with a negative exponent lies outside \(L\).
The \emph{multigraded Betti numbers} of \(L\), regarded as an \(S\)-module,
are given by \cite[Theorem~1.34]{MillerSturmfels}
\begin{equation}\label{eq:koszul}
 \beta_{i,\gamma}(L)=\dim_{\Bbbk}\HH_{i-1}(\Ku_\gamma(L);\Bbbk).
\end{equation}
We take these Betti numbers to be zero for \(i<0\). If \(L\) has a
\(d\)-linear resolution, then \(\beta_{i,\gamma}(L)\ne0\) implies
\(|\gamma|=d+i\). Suppose that \(Q\) is connected on \(m\geq3\)
vertices. By Ficarra and Moradi \cite[Corollary~3.2]{FMPowers},
\(C(Q)^q\) has a \(q(m-2)\)-linear resolution for every \(q\geq1\).
Hence \(\beta_{i,\gamma}(C(Q)^q)\ne0\) implies
\(|\gamma|=q(m-2)+i\).

\section{Secant homology and graph parallelizations}\label{sec:secants}

In this section, we determine when the secant complex \(\Sigma_q(Q)\)
has nonzero reduced homology for a connected graph \(Q\) with at least
one edge. We use generalized ear decompositions with the fewest possible
even ears to construct nonzero homology classes. We also determine which
matching numbers can be realized by positive parallelizations of \(Q\)
that are matching-covered or factor-critical.
A product formula for Betti numbers gives the homological bounds needed
for disconnected graphs.

\subsection{Secant homology}

Regard \(Q\) as the simplicial complex whose nonempty faces are the singletons
\(\{v\}\) for \(v\in V(Q)\) and the pairs \(\{u,v\}\) for adjacent vertices
\(u,v\). For \(q\geq 1\), its \emph{\(q\)-th secant complex} \cite{SturmfelsSullivant} is
\[
 \Sigma_q(Q)=\{F_1\cup\cdots\cup F_q\mid F_1,\ldots,F_q\in Q\}.
\]
Here all unions are taken in \(V(Q)\). We set
\(\Sigma_0(Q)=\{\varnothing\}\) and take \(\Sigma_q(Q)\) to be void
for \(q<0\). Since subsets of faces are faces, we can remove each
repeated vertex from all but one of the faces containing it.
Thus, for \(q\geq0\), a set \(A\) lies in \(\Sigma_q(Q)\) precisely
when it can be partitioned into at most \(q\) parts, each a singleton
or the two ends of an edge. Restricting such a partition to a subset
shows that \(\Sigma_q(Q)\) is a simplicial complex. A partition
with \(k\) pairs has \(|A|-k\) parts, and the pairs form a matching
in \(Q[A]\). A maximum matching therefore gives
\[
 \Sigma_q(Q)=\{A\subseteq V(Q)\mid |A|-\match(Q[A])\leq q\}.
\]

To express the matching condition on the complementary vertex set,
define, for \(r\in\ZZ\),
\[
 \dc(Q,r)=\{T\subseteq V(Q)\mid |T|+\match(Q-T)<r\}.
\]
Deleting one vertex lowers the matching number by at most one, so
\(|T|+\match(Q-T)\) is nondecreasing under inclusion. Hence \(\dc(Q,r)\)
is a simplicial complex. If \(m=|V(Q)|\), then \(V(Q)\setminus A\)
lies outside \(\dc(Q,r)\) precisely when
\(m-|A|+\match(Q[A])\geq r\). It follows that
\begin{equation}\label{eq:alexander}
 \dc(Q,r)^*=\Sigma_{m-r}(Q),
\end{equation}
where \({}^*\) denotes combinatorial Alexander duality.
For \(1\leq r\leq m\), the complexes \(\dc(Q,r)\) and \(\Sigma_{m-r}(Q)\)
are the \emph{cost complex} \(\Theta(Q,r-1)\) and its dual \(\Gamma_{m-r}(Q)\)
in the notation of Ghosh and Selvaraja
\cite[Definitions~4.1 and~6.2 and Lemma~6.3]{GhoshSelvaraja}.
They use these complexes to compute the depths of squarefree powers of
edge ideals of whisker graphs \cite[Theorem~6.8]{GhoshSelvaraja}.

\begin{lemma}\label{lem:secant-koszul}
Let \(Q\) have at least one edge and no isolated vertices. For
\(\mathbf b\in\NN^{V(Q)}\), put \(P=Q^{\one+\mathbf b}\). Choose one
copy of each vertex of \(Q\) in \(P\), identify the set of chosen copies
with \(V(Q)\), and let \(J\) be the set of remaining copies. For every
\(q\geq0\),
\begin{equation}\label{eq:koszul-link}
 \Ku_{q\one-\mathbf b}(C(Q)^q)=\lk_{\Sigma_q(P)}J.
\end{equation}
In particular, \(\Ku_{q\one}(C(Q)^q)=\Sigma_q(Q)\).
If \(Q\) is connected, the reduced homology of \(\Sigma_q(Q)\)
over every field is concentrated in degree \(2q-1\).
\end{lemma}

\begin{proof}
Since \(P\) has no isolated vertices, every singleton is contained in
an edge. Thus \(A\subseteq V(P)\) lies in \(\Sigma_q(P)\) exactly when
a list of \(q\) edges of \(P\) covers \(A\). Repetitions are allowed,
and the empty list covers only \(\varnothing\).

Fix \(F\subseteq V(Q)\). A list of \(q\) edges covering \(J\cup F\)
projects to a list of \(q\) edges of \(Q\) whose incidence vector
\(\mathbf w\) satisfies \(\mathbf w\geq\mathbf b+\one_F\).
Conversely, given such a list in \(Q\), assign distinct incidences at
each vertex to its required copies in \(J\cup F\), and assign the
remaining incidences to any copy of that vertex. Each edge then lifts
to an edge of \(P\), since all copies of adjacent vertices are adjacent.
The resulting list covers \(J\cup F\). The corresponding generator
\(x^{q\one-\mathbf w}\) of \(C(Q)^q\) divides
\(x^{q\one-\mathbf b-\one_F}\) exactly when
\(\mathbf w\geq\mathbf b+\one_F\). This proves \eqref{eq:koszul-link}.
Taking \(\mathbf b=\mathbf0\) gives the diagonal case.

For \(q=0\) we have \(\Sigma_0(Q)=\{\varnothing\}\). If \(Q=K_2\)
and \(q>0\), then \(\Sigma_q(Q)\) is a simplex.
Now suppose \(q\geq1\) and \(Q\) is connected on \(m\geq3\) vertices.
Since \(C(Q)^q\) has a \(q(m-2)\)-linear resolution, a nonzero
\(\beta_{i,q\one}(C(Q)^q)\) requires \(qm=q(m-2)+i\), or \(i=2q\).
By \eqref{eq:koszul}, the only possible nonzero reduced homology
is in degree \(2q-1\).
\end{proof}

\begin{theorem}\label{thm:secant}
Let \(Q\) be connected on \(m\) vertices with at least one edge.
Over any field the reduced homology of \(\Sigma_q(Q)\) is nonzero
exactly for \(0\leq q\leq m-1-\mu(Q)\).
In this range it is concentrated in degree \(2q-1\). In particular,
for \(q\geq0\),
\begin{equation}\label{eq:diag-support}
 D_q(Q):=\beta_{2q,q\one}(C(Q)^q)>0
 \quad\Longleftrightarrow\quad q\leq m-1-\mu(Q).
\end{equation}
Here \(D_0(Q)=1\).
\end{theorem}

\begin{proof}
Lemma~\ref{lem:secant-koszul} gives the concentration, and every
face of \(\Sigma_q(Q)\) has size at most \(2q\). For \(q=0\),
\(\Sigma_0(Q)=\{\varnothing\}\) and \(\mu(Q)\leq m-1\), since a
spanning tree supplies a \(T\)-join for every even \(T\).
For \(q>0\), we prove necessity by contracting edges while preserving
a nonzero top homology class. For sufficiency, we use an ear
decomposition to construct an integral cycle with a coefficient equal
to \(\pm1\).

Suppose that \(z\) is a nonzero cycle in degree \(2q-1\).
Put \(E=\Bbbk^{V(Q)}\) and
\(E_0=\ker(\partial:E\to \Bbbk)\). At any vertex \(v\), write a chain
in exterior degree \(2q\) as \(e_v\wedge z_1+z_0\) using
\(E=\Bbbk e_v\oplus E_0\), with both \(z_i\) wedges in \(E_0\).
Its boundary is \(z_1\). Thus \(z\in\bigwedge^{2q}E_0\), and
the dimension \(m-1\) of \(E_0\) is at least \(2q\).
If \(m>2q+1\), choose a basis \(f_1,\ldots,f_{m-1}\) of \(E_0\)
and expand \(z=\sum_{|I|=2q}c_I f_I\) in the associated exterior
basis. Choose \(I\) with \(c_I\ne0\) and \(j\notin I\).
The coefficient of \(f_{I\cup\{j\}}\) in \(f_j\wedge z\) is
\(\pm c_I\), so \(f_j\wedge z\ne0\). Since \(Q\) is connected,
the edge differences span \(E_0\). By linearity some edge \(uv\)
therefore satisfies \((e_u-e_v)\wedge z\ne0\). Put \(w=e_u-e_v\).

Contracting \(uv\) defines a simplicial map to \(\Sigma_q(Q/uv)\),
since the image of a cover by edges and singletons is again
such a cover \cite[Remark~2.12(1)]{ChoeJung}. The induced map on
chains comes from the quotient \(E\to E/\Bbbk w\). In exterior degree \(2q\) the kernel is
\(w\wedge\bigwedge^{2q-1}E\). Since \(w\wedge z\ne0\), the image
of \(z\) is a nonzero cycle. Since the target has no faces of size \(2q+1\),
its homology class is nonzero. This argument applies successively to
the connected contracted graphs until \(2q+1\) vertices remain.
On that vertex set, the space of cycles of degree \(2q-1\) in the
full simplex is spanned by the boundary of the face on all
\(2q+1\) vertices. Every \(2q\)-subset occurs in that boundary with nonzero coefficient,
so it is a face of the contracted secant complex. After deleting any
vertex, the \(2q\) remaining vertices can therefore be partitioned into
at most \(q\) singletons or edges. Such a partition must consist of
exactly \(q\) disjoint edges. The contracted graph is thus factor-critical. Each contraction joins
two distinct vertex classes, so the contracted edges lift to
a forest of \(m-2q-1\) edges in \(Q\).
Equation~\eqref{eq:frank} gives
\(2\mu(Q)\leq m-1+(m-2q-1)\), or \(q\leq m-1-\mu(Q)\).

For the converse, take a generalized ear decomposition with
\(\varphi(Q)\) even ears. Denote the ears by \(P_j\), their lengths
by \(\ell_j\), and set \(h_j=\lfloor(\ell_j-1)/2\rfloor\).
Start with the initial vertex of \(P_1\) and add the ears in order.
The new vertices at step \(j\) are precisely the \(\ell_j-1\) internal
vertices of \(P_j\), so
\[
 2\sum_j h_j=m-1-\varphi(Q),\qquad
 \sum_j h_j=m-1-\mu(Q).
\]
For \(q\) in the asserted range choose integers \(0\leq k_j\leq h_j\)
with \(\sum_j k_j=q\).
For every \(k_j>0\) close \(P_j\) to a simple oriented cycle \(L_j\)
using a path in the preceding union when the ear is open.
A closed ear with \(k_j>0\) is already a simple cycle.

For each \(L_j\) we use the single-cycle construction of Ghosh and
Selvaraja \cite[Lemma~6.5]{GhoshSelvaraja}. Work in the exterior
algebra over \(\ZZ\) with its augmented boundary. For an oriented
cycle \(L\), put
\(z_L=\sum_{u\to v\ \mathrm{in}\ L}e_u\wedge e_v\).
For \(a\geq1\), let \(z_L^{[a]}\) be the sum over the \(a\)-edge
matchings of \(L\) of the wedge products of their oriented edges.
Edge factors have even exterior degree, so their order does not affect
the sign. The boundary of \(z_L\) vanishes by telescoping, and
\(z_L^a=a!\,z_L^{[a]}\). Hence \(a!\,\partial z_L^{[a]}=0\) over
\(\ZZ\). The integral chain groups are torsion-free, so
\(\partial z_L^{[a]}=0\). The product of the \(z_{L_j}^{[k_j]}\)
over \(j\) with \(k_j>0\) is therefore a cycle. Each nonzero term
uses \(q\) disjoint edges, so its support is a face of size \(2q\)
in \(\Sigma_q(Q)\).

We exhibit a face whose coefficient in this cycle is \(\pm1\).
For each \(j\) with \(k_j>0\), let \(B_j\) consist of \(2k_j\)
consecutive new vertices on \(P_j\), avoiding the initial vertex
if \(j=1\). This is possible since \(2k_j\leq\ell_j-1\).
In \(L_j\) the vertices of \(B_j\) induce a path with a unique
perfect matching. The blocks are disjoint, so these matchings
together give a term supported on their union. To see that this
term occurs only once, let \(j\) be the largest index with \(k_j>0\).
No vertex of \(B_j\) occurs on an earlier cycle, so all \(2k_j\)
vertices of \(B_j\) must come from the last factor. They account for its entire exterior degree and force its
unique matching on \(B_j\). Removing this factor and proceeding in
reverse ear order forces every matching. Thus the coefficient is
\(\pm1\) over \(\ZZ\) and remains nonzero over every field.
Since \(\Sigma_q(Q)\) has no face of size \(2q+1\), the resulting
cycle represents a nonzero homology class.
\end{proof}

\subsection{Betti numbers over the connected components}

To pass from connected graphs to their disjoint unions, we keep track of
both the total Betti numbers and those in multidegree \(q\one\).
For a graph \(Q\) with at least one edge, put
\[
 \mathcal B_Q(t,u)=\sum_{q,i\geq0}\beta_i(C(Q)^q)t^qu^i,\qquad
 \mathcal A_Q(t,u)=\sum_{q,i\geq0}\beta_{i,q\one}(C(Q)^q)t^qu^i.
\]
Each power-zero ideal is the polynomial ring. In the series for a
component \(K_2\) its complementary ideal is the unit ideal.

\begin{proposition}\label{prop:components}
Let \(Q\) have \(m\) vertices, at least one edge, and no isolated
vertices. With connected components \(Q_1,\ldots,Q_c\), one has
\begin{equation}\label{eq:products}
 \mathcal B_Q=(1+tu)^{c-1}\prod_{\ell=1}^c\mathcal B_{Q_\ell},
 \qquad
 \mathcal A_Q=(1+tu)^{c-1}\prod_{\ell=1}^c\mathcal A_{Q_\ell}.
\end{equation}
In particular, \(\beta_{i,q\one}(C(Q)^q)\ne0\) if and only if
\(i=2q-j\) for an integer \(j\) with
\[
 0\leq j\leq c-1,\qquad 0\leq q-j\leq m-c-\mu(Q).
\]
The largest such exponent \(q\) is
\begin{equation}\label{eq:last-diagonal}
 \eta(Q)=m-1-\mu(Q).
\end{equation}
Every nonzero \(\beta_{i,q\one}(C(Q)^q)\) satisfies
\begin{equation}\label{eq:diagonal-index}
 i\leq m-1-b(Q).
\end{equation}
\end{proposition}

\begin{proof}
It suffices to consider \(Q=H_1\sqcup H_2\), where each \(H_i\) is a
nonempty union of components. Put \(L_i=C(H_i)\) and \(M_i=x_{V(H_i)}\).
Then \(C(Q)=M_2L_1+M_1L_2\). Write
\(J_a^{(q)}=(M_2L_1)^a(M_1L_2)^{q-a}\) for \(0\le a\le q\).
In the Betti splitting of \cite[proof of Theorem~4.1]{FMComp},
the intersection at each step is
\[
 J_a^{(q)}\cap\sum_{b=0}^{a-1}J_b^{(q)}
   =M_1M_2 J_{a-1}^{(q-1)}\qquad(1\le a\le q).
\]
The maps on Tor vanish in every multidegree. Tensoring resolutions over
the disjoint variable sets, we see that the summands \(J_a^{(q)}\)
contribute the product of the two total Betti series. They also give
the product of the diagonal series, since subtracting the monomial
shifts from \(q\one\) leaves the diagonals for powers \(a\) and \(q-a\)
on the two graphs. The intersections contribute \(tu\) times each
product. Indeed, they come from power \(q-1\) with homological index
raised by one, and multiplication by \(M_1M_2=x_{V(Q)}\) shifts
the \((q-1)\)-diagonal to the \(q\)-diagonal. Iterating over the components
gives \eqref{eq:products}.

In the diagonal product, a connected factor has nonzero terms
\(t^{q_\ell}u^{2q_\ell}\) for all
\(0\leq q_\ell\leq |V(Q_\ell)|-1-\mu(Q_\ell)\) by
Theorem~\ref{thm:secant}. Thus \(\sum_\ell q_\ell\) fills the
integer interval from zero to \(m-c-\mu(Q)\).
The term \((tu)^j\) in \((1+tu)^{c-1}\) increases each exponent
by \(j\). The coefficients are nonnegative, giving the
stated support. Maximizing \(q\) gives \eqref{eq:last-diagonal}.
For \eqref{eq:diagonal-index}, use
\(2q_\ell\leq |V(Q_\ell)|-1-b(Q_\ell)\) from \eqref{eq:order-bound}
and \(j\leq c-1\).
\end{proof}

We now use Alexander duality to turn the bounds on diagonal Betti
numbers into bounds on the homology of \(\dc(Q,r)\).

\begin{corollary}\label{prop:matching-homology}
Let \(Q\) be a graph without isolated vertices and let \(p,r\in\ZZ\).
Put \(m=|V(Q)|\) and \(q=m-r\). If \(Q\ne\varnothing\) and \(q\geq0\),
then
\begin{equation}\label{eq:matching-betti}
 \dim_{\Bbbk}\HH_{p-1}(\dc(Q,r);\Bbbk)
 =\beta_{m-p-1,\,q\one}(C(Q)^q).
\end{equation}
For every integer \(r\) and every \(Q\) without isolated vertices,
including the empty graph, one has
\[
 \HH_{p-1}(\dc(Q,r);\Bbbk)\ne0
 \quad\Longrightarrow\quad
 r-1\geq\mu(Q)\quad\text{and}\quad p\geq b(Q).
\]
\end{corollary}

\begin{proof}
Suppose first that \(Q\ne\varnothing\) and \(q=m-r\geq0\).
By Alexander duality and \eqref{eq:alexander}, the homology in degree
\(p-1\) on \(\dc(Q,r)\) has the same dimension as the homology in
degree \(m-p-2\) on \(\Sigma_q(Q)\).
Lemma~\ref{lem:secant-koszul} identifies this secant complex with
the upper Koszul complex at \(q\one\), so \eqref{eq:koszul}
changes the latter index to \(m-p-1\) in the Betti number.
This proves \eqref{eq:matching-betti}. Nonvanishing now implies
\(q\leq m-1-\mu(Q)\) and \(m-p-1\leq m-1-b(Q)\) by
\eqref{eq:last-diagonal} and \eqref{eq:diagonal-index}, respectively.
If \(Q\ne\varnothing\) and \(r>m\), then \(\dc(Q,r)\) is a simplex
and has zero reduced homology. If \(Q=\varnothing\), the only
nonvanishing case is \(r\geq1\) and \(p=0\), which satisfies both bounds.
\end{proof}

\subsection{Positive parallelizations}

To attain the bounds in Corollary~\ref{prop:matching-homology}, we
choose vertex multiplicities on each component so that the matching
number has a prescribed value and the faces of \(\dc\) can be described
explicitly.
For either a bipartite matching-covered graph \(P\) or a connected
factor-critical graph \(P\) with at least one edge, put \(k=\match(P)\).
Then
\begin{equation}\label{eq:matching-types}
 \dc(P,k+1)=
 \begin{cases}
  2^A\cup 2^B & \text{if \(P\) is bipartite with parts \(A,B\)},\\
  \{\varnothing\} & \text{if \(P\) is factor-critical}.
 \end{cases}
\end{equation}
If \(T\) lies in one part, say \(A\), a perfect matching restricts
to a matching saturating \(A\setminus T\) in \(P-T\).
Thus \(|T|+\match(P-T)=k\). Deleting two opposite vertices gives
weight \(k+1\), and weight is nondecreasing under inclusion.
In the factor-critical case already a singleton gives weight \(k+1\).

For both types \(\mu(P)=k\) by \eqref{eq:frank}. If \(P\) is
factor-critical, then \(|V(P)|=2k+1\) and \(\varphi(P)=0\).
If \(P\) is bipartite matching-covered, then \(|V(P)|=2k\).
For any edge \(xy\), the contraction \(P/xy\) is factor-critical.
Deleting the contracted vertex leaves \(P-\{x,y\}\). To delete any
other vertex \(w\), take a perfect matching of \(P\) with \(w\) and
the endpoint of \(xy\) in the opposite part removed. It gives
a perfect matching of \((P/xy)-w\). Thus one contraction suffices,
and the even order of \(P\) forces \(\varphi(P)=1\).

\begin{lemma}\label{lem:parallel}
Let \(Q\) be connected with at least one edge. If \(Q\) is bipartite, the
minimum matching number of a positive matching-covered
parallelization is \(\mu(Q)\). If \(Q\) is nonbipartite, the
minimum matching number of a positive factor-critical
parallelization is also \(\mu(Q)\).
In each case every larger matching number is attained by a
positive parallelization of the same type.
\end{lemma}

\begin{proof}
Put \(n=|V(Q)|\). If \(Q\) is bipartite, the minimum order of a
positive matching-covered parallelization is \(n+\varphi(Q)-1\)
by \cite[Theorem~3.11]{LTT}. By \eqref{eq:frank} this is \(2\mu(Q)\).
If \(Q\) is nonbipartite, the minimum number of additional vertex copies
needed for a factor-critical parallelization equals the minimum number
of edges whose contraction makes \(Q\) factor-critical
\cite[Theorems~2.13 and~3.8]{MoralesDung}. Both minima are zero when
\(Q\) itself is factor-critical. By \eqref{eq:frank}, the minimum order
in this case is \(n+\varphi(Q)=2\mu(Q)+1\). A perfect matching covers
every vertex in the bipartite case, and a maximum matching leaves just one
vertex uncovered in the factor-critical case. Thus the minimum matching
number is \(\mu(Q)\) in both cases.

Fix any edge \(uv\) of \(Q\). In a positive parallelization of the
required type, choose copies \(x,y\) of \(u,v\), respectively, and
duplicate them to obtain \(x',y'\). In the matching-covered case, extend
each old perfect matching by the edge \(x'y'\). Every edge has the
same endpoint labels as an old edge, so permuting copies of the same
label puts it in a perfect matching. In the factor-critical case,
deleting an old vertex leaves a perfect matching on the remaining old
vertices, to which we add \(x'y'\). After deleting \(x'\), match \(y'\)
to \(x\) and use a perfect matching of the old graph with \(x\) deleted.
Deleting \(y'\) is symmetric (see also \cite[Corollary~2.13]{LT}).
In either case the order increases by two and the matching number by
one. Iterating along \(uv\) gives every larger matching number.
\end{proof}

\begin{corollary}\label{cor:odd-beginning}
Let \(Q\) be a connected nonbipartite graph and let \(\varphi^*(Q)\)
be the least number of even ears in a generalized ear decomposition
beginning with an odd cycle. Then
\begin{equation}\label{eq:odd-beginning}
 \varphi^*(Q)=\varphi(Q).
\end{equation}
\end{corollary}

\begin{proof}
The minimum matching number of a positive factor-critical parallelization
is \((|V(Q)|-1+\varphi^*(Q))/2\) by \cite[Proposition~2.6 and Theorem~3.5]{LT}
and \(\mu(Q)\) by Lemma~\ref{lem:parallel}. The equality follows from
\eqref{eq:frank}.
\end{proof}

If \(Q\) is connected, nonbipartite, and has no bridges, then
\(\varphi(Q)\) is also the minimum number of even ears in an ordinary
ear decomposition \cite[Lemma~3.7]{LTT}.
In this case Morales and Nguyen Thi Dung \cite[Theorem~5.4]{MoralesDung}
proved that the minimum is attained by an ordinary ear decomposition
starting with an odd cycle, answering the question of Lam and Trung
\cite[Remark~3.11]{LT}.

\begin{corollary}\label{cor:fixed-order}
Let \(Q\) be connected on \(n\) vertices with at least one edge, and
\(\delta=b(Q)\). For every \(m\geq n\),
\begin{equation}\label{eq:fixed-order}
 \min_{\substack{\mathbf a\geq\one\\|\mathbf a|=m}}
 \mu(Q^{\mathbf a})
 =\max\left\{\mu(Q),\
            \left\lceil\frac{m-1+\delta}{2}\right\rceil\right\}.
\end{equation}
\end{corollary}

\begin{proof}
The right side is a lower bound by \eqref{eq:order-bound} and
Lemma~\ref{lem:mu-parallelization}. Lemma~\ref{lem:parallel} gives a positive
parallelization \(P\) of order \(m_0=2\mu(Q)+1-\delta\) with
\(\match(P)=\mu(Q)\). For both graph types,
\(\mu(P)=\match(P)\) by the computation at \eqref{eq:matching-types}.

For \(n\leq m\leq m_0\), let \(P_m\) be the subgraph of \(P\) induced by
\(m\) copies chosen so that every label is represented.
Lemma~\ref{lem:mu-parallelization} gives
\[
 \mu(Q)\leq\mu(P_m)\leq\mu(P)=\mu(Q).
\]
For \(m\geq m_0\) of the same parity as \(m_0\), apply
Lemma~\ref{lem:parallel} at matching number \((m-1+\delta)/2\) to obtain
a parallelization \(P_m\) of order \(m\) with \(\mu(P_m)=(m-1+\delta)/2\).
For the other parity, obtain \(P_m\) from \(P_{m+1}\) by deleting one
extra copy, keeping every label. By Lemma~\ref{lem:mu-parallelization},
\(\mu(P_m)\leq\mu(P_{m+1})=(m+\delta)/2\). Since \(m-1+\delta\) is odd,
\eqref{eq:order-bound} gives the same lower bound
\(\lceil(m-1+\delta)/2\rceil=(m+\delta)/2\).
\end{proof}

\section{Depths of powers of edge ideals}\label{sec:all-degrees}

In this section, we prove Theorem~\ref{thm:edge} by comparing the degree complexes of
\(I(G)^s\) with independence complexes of induced subgraphs. A nonzero
homology group of a link yields an admissible set and hence a lower bound
for the depth. Conversely, for each admissible set we construct a
multidegree that gives the corresponding upper bound. The same
construction proves persistence of local cohomology at the depth index.

\subsection{Degree complexes and the lower bound}

Fix \(\mathbf a\in\NN^{V(G)}\) and put \(P=G^{\mathbf a}\). We first observe that
\[
 x^{\mathbf a}\in I(G)^s \quad\Longleftrightarrow\quad \match(P)\geq s.
\]
Indeed, if a product of \(s\) edge monomials divides \(x^{\mathbf a}\),
at most \(a_v\) of its factors use vertex \(v\), counting repetitions.
Assign a distinct copy of \(v\) to each occurrence. The resulting edges
form a matching in \(P\). Conversely, projecting a matching of size \(s\)
onto \(G\) gives a product of \(s\) edge monomials dividing \(x^{\mathbf a}\)
\cite[cf.\ Lemmas~1.2 and~1.5]{LT}.

For \(X\subseteq V(G)\), let \(S_X=S_G[x_v^{-1}:v\in X]\).
If \(X\) contains an edge \(uv\), then \((x_ux_v)^s\in I(G)^s\) is a unit
in \(S_X\), so \(I(G)^sS_X=S_X\). In particular,
\(x^{\mathbf a}\in I(G)^sS_X\), and hence \(X\notin\Delta_{\mathbf a}(s)\)
by the definition of the degree complex.
It follows that every face of \(\Delta_{\mathbf a}(s)\) is independent.

Suppose now that \(X\in\Ind(G)\). Each edge meeting \(X\) gives
a linear generator on \(N_G(X)\),
and every edge meeting \(N_G(X)\) gives a multiple of one of
these generators. The remaining edges lie in \(R_X\). Hence
\[
 I(G)S_X=(x_y:y\in N_G(X))S_X+I(R_X)S_X.
\]
Let \(A_X\subseteq V(P)\) consist of all copies of the vertices in
\(N_G(X)\). In a product dividing \(x^{\mathbf a}\) in \(S_X\),
the maximum number of linear factors from the first summand is \(|A_X|\).
By the matching criterion above, the maximum number of edge factors
from \(I(R_X)\) is \(\match(P-A_X)\), since the copies of vertices in
\(X\) are isolated in \(P-A_X\). The two sets of generators use disjoint
variables, so both maxima are attained simultaneously. Taking the
\(s\)-th power of the displayed sum gives
\begin{equation}\label{eq:degree-complex}
 \Delta_{\mathbf a}(s)=\{X\in\Ind(G):A_X\in\dc(P,s)\}.
\end{equation}

For \(T\subseteq V(P)\), write
\[
 L_T=\{X\in\Ind(G):A_X\subseteq T\}.
\]
Let \(U\) be the set of labels of \(P-T\). Then
\(L_T=\Ind(G-N_G(U))\), since the condition on \(X\) is that it
has no neighbors among the labels in \(U\). Since \(\dc(P,s)\) is
closed under taking subsets, \eqref{eq:degree-complex} gives
\[
 \Delta_{\mathbf a}(s)=\bigcup_{T\in\dc(P,s)}L_T.
\]
To pass from a link in this union to a link in one of the \(L_T\), we
use a map of face posets. For a finite poset \(\mathcal X\), let
\(\mathcal O(\mathcal X)\) denote its \emph{order complex}, whose faces are
the chains in \(\mathcal X\), including the empty chain.

For a vertex \(v\) of a simplicial complex \(\Gamma\), the deletion
\(\Gamma-v\) and the star of \(v\) have union \(\Gamma\) and
intersection \(\lk_\Gamma v\). Since the star is a cone, the
Mayer--Vietoris sequence gives the exact sequence
\begin{equation}\label{eq:vertex-deletion}
 \HH_h(\lk_\Gamma v;\Bbbk)\longrightarrow
 \HH_h(\Gamma-v;\Bbbk)\longrightarrow
 \HH_h(\Gamma;\Bbbk)\longrightarrow
 \HH_{h-1}(\lk_\Gamma v;\Bbbk).
\end{equation}
If the link has zero reduced homology, deletion preserves
all reduced homology groups.

\begin{lemma}\label{lem:poset-deletion}
Let \(f:\mathcal X\to\mathcal Y\) be an order-preserving map of
finite posets, with \(\mathcal Y\) having a least element.
If \(\HH_h(\mathcal O(\mathcal X);\Bbbk)\ne0\), there are
\(y\in\mathcal Y\) and \(p\ge0\) such that
\[
 \HH_{h-p}(\mathcal O(f^{-1}(\mathcal Y_{\le y}));\Bbbk)\ne0,
 \qquad
 \HH_{p-1}(\mathcal O(\mathcal Y_{>y});\Bbbk)\ne0.
\]
\end{lemma}

\begin{proof}
On the disjoint union \(\mathcal X\sqcup\mathcal Y\) keep the two
orders and put \(x<y\) when \(f(x)\le y\). In this mapping cylinder
poset, the retraction onto \(\mathcal Y\) sends \(x\) to \(f(x)\)
and is pointwise above the identity. Hence the order complex is
homotopy equivalent to \(\mathcal O(\mathcal Y)\)
\cite[proof of Theorem~1.1]{Barmak}. The latter is a cone on the least
element of \(\mathcal Y\), so the cylinder has zero reduced homology.

Delete \(\mathcal Y\) from the smallest elements up. At \(y\) the lower
set is \(f^{-1}(\mathcal Y_{\le y})\), since the elements of
\(\mathcal Y\) strictly below \(y\) have been removed. The strict
upper set is \(\mathcal Y_{>y}\), since elements of \(\mathcal X\)
can only be below \(y\). A chain in the link of \(y\) is the union
of a chain in each of these sets, so the link is the join of their
order complexes. Choose the first deletion after which homology in
degree \(h\) is nonzero. Such a deletion exists because the
cylinder is acyclic and \(\mathcal O(\mathcal X)\) has nonzero
homology in degree \(h\). The link at that deletion has nonzero
homology in degree \(h\) by \eqref{eq:vertex-deletion}.
The K\"unneth formula for this join over \(\Bbbk\) then gives
nonzero groups of degrees \(h-p\) and \(p-1\) in the two factors,
since \((h-p)+(p-1)+1=h\).
\end{proof}

We apply Lemma~\ref{lem:poset-deletion} to the face poset of a link in
\(\Delta_{\mathbf a}(s)\). The lower fiber gives a link on the remaining
vertices, and the strict upper interval determines both the bound on
\(\mu(G[U])\) and the homological shift.

\begin{lemma}\label{lem:witness}
If \(F\in\Delta_{\mathbf a}(s)\), \(\mathbf a|_F=0\), and
\(\HH_h(\lk_{\Delta_{\mathbf a}(s)}F;\Bbbk)\ne0\),
there exist \(U\) admissible at \(s\) and \(p\ge b(G[U])\)
such that
\[
 F\in\Ind(R_U),\qquad
 \HH_{h-p}(\lk_{\Ind(R_U)}F;\Bbbk)\ne0.
\]
\end{lemma}

\begin{proof}
Use \(P=G^{\mathbf a}\) and the sets \(A_X\) from
\eqref{eq:degree-complex}. Let \(\mathcal X\) be the poset of
nonempty faces of \(\lk_{\Delta_{\mathbf a}(s)}F\), and let
\(\mathcal Y=\{T\in\dc(P,s):A_F\subseteq T\}\), which has least
element \(A_F\) by \eqref{eq:degree-complex}. By the same formula,
\(X\mapsto A_{X\cup F}\) is an order-preserving map
\(\mathcal X\to\mathcal Y\).
For \(T\in\mathcal Y\) its lower fiber is the poset of nonempty
faces of \(\lk_{L_T} F\). Indeed \(A_{X\cup F}=A_X\cup A_F\),
and \(A_F\subseteq T\), so the fiber condition is \(X\cup F\in L_T\).
Conversely, if \(X\cup F\in L_T\), then
\(A_{X\cup F}\subseteq T\in\dc(P,s)\). This puts \(X\cup F\)
in \(\Delta_{\mathbf a}(s)\) by \eqref{eq:degree-complex}.
Subtracting \(T\) identifies the strict upper interval
\(\mathcal Y_{>T}\) with the poset of nonempty faces of
\[
 \lk_{\dc(P,s)}T=\dc(P-T,s-|T|).
\]
Indeed, adjoining \(W\subseteq V(P)\setminus T\) to \(T\) gives
the test \(|W|+\match((P-T)-W)<s-|T|\). The order complexes of
these face posets are barycentric subdivisions.
Lemma~\ref{lem:poset-deletion} therefore yields \(T,p\) such that
\begin{equation}\label{eq:filtered-witness}
 \HH_{h-p}(\lk_{L_T}F;\Bbbk)\ne0,\qquad
 \HH_{p-1}(\dc(P-T,s-|T|);\Bbbk)\ne0.
\end{equation}

For this \(T\), put \(Q=P-T\), let \(U\) be its set of labels, and
let \(U_0\) be the set of isolated vertices of \(G[U]\). Then
\[
 G-N_G(U)=R_U\sqcup G[U_0].
\]
Indeed, the vertices of \(U\) that survive deletion of \(N_G(U)\)
are precisely those in \(U_0\), and all their neighbors in \(G\) are
deleted. Since \(\mathbf a|_F=0\) and each label in \(U\) has a copy
in \(P\), we have \(F\cap U=\varnothing\). Thus every vertex of
\(U_0\) would be a cone vertex of \(\lk_{L_T}F\). Since the first
group in \eqref{eq:filtered-witness} is nonzero, \(U_0=\varnothing\).
Hence \(L_T=\Ind(R_U)\), and the first group gives the asserted
nonvanishing on \(\lk_{\Ind(R_U)}F\).

As a positive parallelization of \(G[U]\), the graph \(Q\) also has
no isolated vertices and satisfies \(b(Q)=b(G[U])\).
Applying Corollary~\ref{prop:matching-homology} to
the second group in \eqref{eq:filtered-witness} and using
Lemma~\ref{lem:mu-parallelization}, we obtain
\[
 p\ge b(Q)=b(G[U]),\qquad
 \mu(G[U])\le\mu(Q)\le s-|T|-1.
\]
In particular, \(U\) is admissible at \(s\).
\end{proof}

\subsection{Realizing the candidate depths}

For each admissible set \(U\), we construct a multidegree in which
\(H^{b(G[U])+d_1(R_U)}_{\m_G}(S_G/I(G)^s)\) is nonzero. This gives
the upper bound in \eqref{eq:edge-depth}. When \(U\ne\varnothing\),
we choose the vertex multiplicities on \(U\) so that the component
matching numbers sum to \(s-1\). For each face of \(\Ind(R_U)\), we
will see that each bipartite component of \(G[U]\) contributes one
suspension to the link in the degree complex.

\begin{lemma}\label{lem:realization}
Let \(U\) be admissible at \(s\). There are multidegrees
\(\mathbf c_t\in\NN^{V(G)}\) of support \(U\) for \(t\ge s\)
such that all the complexes \(\Delta_{\mathbf c_t}(t)\) coincide.
They contain \(\Ind(R_U)\), and for every
\(F\in\Ind(R_U)\) and every \(j\),
\begin{equation}\label{eq:upper-links}
 \HH_{j+b(G[U])}(\lk_{\Delta_{\mathbf c_t}(t)}F;\Bbbk)
 \cong \HH_j(\lk_{\Ind(R_U)}F;\Bbbk).
\end{equation}
If \(U\ne\varnothing\), then \(\match(G^{\mathbf c_t})=t-1\) for every
\(t\geq s\), and for any fixed edge \(uv\) of \(G[U]\) we can take
\(\mathbf c_{t+1}=\mathbf c_t+\one_{\{u,v\}}\).
In particular,
\begin{equation}\label{eq:persistence}
 b(G[U])+\mathcal L_1(R_U)\subseteq\mathcal L_t(G)
 \qquad\text{for all }t\geq s.
\end{equation}
\end{lemma}

\begin{proof}
If \(U=\varnothing\), take \(\mathbf c_t=0\). Then
\(\Delta_{\mathbf c_t}(t)=\Ind(G)\), and \eqref{eq:persistence}
follows from \eqref{eq:takayama} and \eqref{eq:first-power-support}.

Suppose \(U\ne\varnothing\) and fix an edge \(uv\) of \(G[U]\).
By Lemma~\ref{lem:parallel}, each component \(Q_i\) of \(G[U]\)
has a positive parallelization of matching number \(\mu(Q_i)\)
that is matching-covered if \(Q_i\) is bipartite and factor-critical
otherwise. Their matching numbers sum to \(\mu(G[U])\leq s-1\).
Duplicating the endpoints of \(uv\) increases this sum by one and
preserves the matching properties, as in the proof of
Lemma~\ref{lem:parallel}. Repeat until the sum is \(s-1\) to obtain
\(\mathbf c_s\), taking zero multiplicities outside \(U\). For
\(t\geq s\), put \(\mathbf c_{t+1}=\mathbf c_t+\one_{\{u,v\}}\).

Let \(P_i\) be the components of \(G^{\mathbf c_t}\). For each \(i\),
\(|T|+\match(P_i-T)\ge\match(P_i)\) for every \(T\subseteq V(P_i)\).
The sum of the matching numbers is \(t-1\), so the test in
\eqref{eq:degree-complex} requires equality on every component.
Thus \(A_X\cap V(P_i)\in\dc(P_i,\match(P_i)+1)\) for all \(i\).
By \eqref{eq:matching-types}, the faces of \(\Delta_{\mathbf c_t}(t)\)
are the independent sets with no neighbors in the nonbipartite
components of \(G[U]\) and with neighbors on at most one side of each
bipartite component. These conditions depend only on \(G\) and \(U\),
giving the common complex \(\Delta\).

In each bipartite component choose an edge and retain its two
endpoints, one on each side. The retained pair is a copy of
\(S^0\) in the degree complex, since each endpoint is a face
and the endpoints are adjacent in \(G\). Distinct pairs lie in
distinct components of \(G[U]\), and \(R_U\) has no neighbors in
\(U\). Hence the subcomplex of \(\Delta\) induced by the retained
vertices and \(V(R_U)\) is
\[
 \Gamma=\Ind(R_U)*Z_1*\cdots*Z_{b(G[U])},
\]
where each \(Z_i\) is the complex of two vertices with no edge.

Let \(w\) be a vertex of \(\Delta\) outside \(\Gamma\). Then \(w\in
N_G[U]\), and \(w\) has a neighbor in \(U\) since \(G[U]\) has no
isolated vertices. Choose a component \(Q_i\) containing such a
neighbor. By the face criterion applied to \(\{w\}\), \(Q_i\) is
bipartite. Name its parts \(A_i,B_i\) so that all neighbors of \(w\)
in \(Q_i\) belong to \(A_i\), and let \(z\) be the retained vertex
in \(B_i\). If \(X\) is any face containing \(w\), then
\(N_G(X)\cap V(Q_i)\) meets \(A_i\) and hence is contained in
\(A_i\). Thus \(z\) has no neighbor in \(X\). Moreover, all neighbors
of \(z\) in \(U\) belong to \(A_i\). It follows that \(X\cup\{z\}\)
is independent and still satisfies the face criterion.

Fix \(F\in\Ind(R_U)\). In \(\lk_\Delta F\), delete the vertices
outside \(\Gamma\) one at a time. At the deletion of \(w\), its
chosen vertex \(z\) lies outside \(F\) and is still present. If
\(Y\) belongs to the link of \(w\) at this step, then
\(F\cup Y\cup\{w\}\) is a face of \(\Delta\). By the preceding
paragraph we can adjoin \(z\), so \(Y\cup\{z\}\) remains in the
link of \(w\). This link is therefore a cone, and the deletion
preserves reduced homology by \eqref{eq:vertex-deletion}.
After all deletions the remaining complex is
\[
 \lk_\Gamma F=\lk_{\Ind(R_U)}F*Z_1*\cdots*Z_{b(G[U])}.
\]
Joining with each two-point complex \(Z_i\) gives one suspension.
This proves the shift in \eqref{eq:upper-links}.

For \(i\in\mathcal L_1(R_U)\), choose \(F\) by
\eqref{eq:first-power-support}. Equations~\eqref{eq:upper-links}
and \eqref{eq:takayama} give nonvanishing in index \(i+b(G[U])\)
at multidegree \(\mathbf c_t-\one_F\) for every \(t\geq s\).
\end{proof}

We now combine the lower bound from Lemma~\ref{lem:witness} with the
upper bound from Lemma~\ref{lem:realization}.

\begin{proof}[Proof of Theorem~\ref{thm:edge}]
Let \(m_s\) denote the minimum on the right-hand side of \eqref{eq:edge-depth}.
To see that \(m_s\le d_s(G)\), choose \(\mathbf a,F,h\) with a nonzero link group in
\eqref{eq:degree-depth} and \(|F|+h+1=d_s(G)\).
Lemma~\ref{lem:witness} gives admissible \(U\) and \(p\ge b(G[U])\)
with a nonzero link group in degree \(h-p\) on \(\Ind(R_U)\).
By \eqref{eq:first-power-support},
\[
 b(G[U])+d_1(R_U)
 \le b(G[U])+|F|+h-p+1
 \le d_s(G).
\]
Conversely, for every admissible \(U\), apply \eqref{eq:persistence}
with \(t=s\) and \(i=d_1(R_U)\) to get
\(d_s(G)\le b(G[U])+d_1(R_U)\).
Taking the minimum gives \(d_s(G)\le m_s\), as desired.
\end{proof}

\begin{remark}\label{rem:initial-depth-one}
Suppose that \(d_1(G)=1\). Then the depth sequence is
\[
 (d_s(G))_{s\geq1}=
 \begin{cases}
 (1,1,1,\ldots) & \text{if \(G\) is bipartite},\\
 (1,0,0,\ldots) & \text{if \(G\) is nonbipartite}.
 \end{cases}
\]
Indeed, first-power depth is additive on connected components, and each
nonempty component has positive first-power depth. Hence \(G\) is
connected. If \(G\) is bipartite, its stable depth is \(b(G)=1\) by
Corollary~\ref{cor:edge-consequences}\textup{(i)}. If \(G\) is
nonbipartite, then \(d_2(G)=0\) by Hien, Lam, and N.\,V.~Trung
\cite{HLT}. Monotonicity now gives the asserted sequence in each case.
In particular,
the nonincreasing sequence \((1,1,0,0,\ldots)\) cannot be realized as
\((d_s(G))_{s\geq1}\) for any finite simple graph \(G\).
\end{remark}

\begin{corollary}\label{cor:depth-persistence}
If \(d_s(G)=i\), then \(H^i_{\m_G}(S_G/I(G)^t)\ne0\) for every
\(t\geq s\). Moreover, for any multidegree \(\mathbf z\) witnessing
nonvanishing at \(s\), the nonvanishing at each \(t\geq s\) can be
witnessed in a multidegree with the same set of negative coordinates.
\end{corollary}

\begin{proof}
Let \(F\) be the set of negative coordinates of \(\mathbf z\),
let \(\mathbf a\) be its nonnegative part, and put \(h=i-|F|-1\).
By \eqref{eq:takayama}, the link of \(F\) in \(\Delta_{\mathbf a}(s)\)
has nonzero reduced homology in degree \(h\).
Apply Lemma~\ref{lem:witness} to obtain \(U\) and \(p\), and put
\(b=b(G[U])\). Since \(U\) is admissible, Theorem~\ref{thm:edge}
gives \(i\leq b+d_1(R_U)\). By \eqref{eq:first-power-support}
the nonzero link group on \(\Ind(R_U)\) gives
\[
 i\leq b+d_1(R_U)\leq b+|F|+h-p+1=i+b-p\leq i,
\]
where the last inequality uses \(p\geq b\). Hence \(p=b\), and
\(\lk_{\Ind(R_U)}F\) has nonzero reduced homology in degree \(h-b\).
With \(\mathbf c_t\) as in Lemma~\ref{lem:realization},
\eqref{eq:upper-links} and \eqref{eq:takayama} give nonvanishing
in index \(i\) at the multidegree \(\mathbf c_t-\one_F\) for every
\(t\geq s\). Since \(F\subseteq V(R_U)\) and \(\mathbf c_t\) is
supported on \(U\), the negative coordinates are exactly \(F\).
\end{proof}

For a connected graph \(G\), Hien, Lam, and N.\,V.~Trung conjectured
that \(H^1_{\m_G}(S_G/I(G)^s)\ne0\) implies
\(H^1_{\m_G}(S_G/I(G)^{s+1})\ne0\)
\cite[Conjecture~3.6]{HLT}. Corollary~\ref{cor:depth-persistence}
proves this implication when \(d_s(G)=1\) and gives nonvanishing for
every \(t\geq s\). Their conjecture also includes the case in which
\(d_s(G)=0\) and \(H^1_{\m_G}(S_G/I(G)^s)\ne0\).

Theorem~\ref{thm:edge} also extends an upper bound of Nguyen, Truong,
and Vu. For a connected subgraph with \(t\geq1\) edges and vertex
set \(U\), they proved \(d_{t+1}(G)\leq1+d_1(R_U)\) under the
assumptions that \(G[N_G[U]]\) is bipartite and \(R_U\) is weakly
chordal \cite[Lemma~1.2]{NTV}. The same bound holds for every such
connected subgraph. Indeed, each vertex set of even cardinality in
\(U\) admits a join in a spanning tree of \(G[U]\) by
Lemma~\ref{lem:t-join-existence}. Hence
\(\mu(G[U])\leq |U|-1\leq t\), so \(U\) is admissible at \(t+1\).
Since \(b(G[U])\leq1\), the bound follows from Theorem~\ref{thm:edge}.

\section{Applications of the edge ideal formula}\label{sec:applications}

In this section, we deduce the stable depth and its first exponent
from Theorem~\ref{thm:edge} and prove persistence of associated primes
using Corollary~\ref{cor:monotonicity}. We then extend the depth formula
to all ideals generated by quadratic monomials. For fully whiskered
graphs, we compute the depth function when the base graph is a forest.
When the base graph is connected and contains a cycle, its girth
determines the first strict inequality in the Herzog--Hibi--Qureshi bound.

\subsection{The index of depth stability}\label{sec:depth-stability}

The stable value is the smallest depth that occurs by
Corollary~\ref{cor:monotonicity}.
For a threshold \(d\geq0\), \eqref{eq:edge-depth} gives the
first exponent with \(d_s(G)\leq d\), whenever such an exponent
exists. It is the minimum of \(\mu(G[U])+1\) over sets \(U\)
such that \(G[U]\) has no isolated vertices and
\(b(G[U])+d_1(R_U)\leq d\).

\begin{proof}[Proof of Corollary~\ref{cor:edge-consequences}\textup{(i), (ii)}]
The first-power depth is additive over disjoint graph components
by tensoring their minimal free resolutions over \(\Bbbk\) and
applying Auslander--Buchsbaum. It is positive for every
nonempty graph by \eqref{eq:first-power-support}, since the
independence complex then has a vertex.

Let \(U\) be a set with no isolated vertices in \(G[U]\). Each
bipartite component of \(G\) meeting \(U\) contributes at least
one to \(b(G[U])\). Each bipartite component disjoint from \(U\)
remains a component of \(R_U\) and contributes at least one to
\(d_1(R_U)\). Thus each candidate is at least \(b(G)\).

Take \(U\) to be the set of nonisolated vertices of \(G\). Then
\(R_U\) consists of the isolated vertices, each contributing one
to \(d_1(R_U)\), and the candidate equals \(b(G)\). This set is
admissible for all \(s\geq\mu(G)+1\). The first exponent reaching
\(b(G)\) is therefore given by \eqref{eq:edge-dstab}.
\end{proof}

The stable value \(b(G)\) recovers T.\,N.~Trung's formula
\cite[Theorem~4.4]{TrungStability}. To compare the stability indices,
we first identify the powers of depth zero. Let \(G\) be any nonempty
graph. Since \(d_1(R_U)=0\) precisely when \(R_U=\varnothing\), a set
admissible at \(s\) contributes zero to \eqref{eq:edge-depth} precisely
when \(U\) dominates \(G\) and every component of \(G[U]\) is
nonbipartite. Here \(U\) \emph{dominates} \(G\) if \(N_G[U]=V(G)\).
Following Lam and Trung, we call a graph \emph{strongly nonbipartite}
if all its components are nonbipartite.

For each connected nonbipartite graph \(H\), \eqref{eq:frank} and
Corollary~\ref{cor:odd-beginning} give
\[
 \mu(H)=\frac{|V(H)|-1+\varphi(H)}{2}
         =\frac{|V(H)|-1+\varphi^*(H)}{2}=\mu^*(H),
\]
where \(\mu^*\) is the invariant of \cite{LT}. By additivity,
\(\mu(G[U])=\mu^*(G[U])\) whenever \(G[U]\) is strongly nonbipartite.
Such an induced subgraph has no isolated vertices. Since \(d_s(G)=0\)
if and only if \(\m_G\in\operatorname{Ass}_{S_G}(S_G/I(G)^s)\),
we recover Lam and N.\,V.~Trung's criterion \cite[Theorem~3.6]{LT}.
The homogeneous maximal ideal is associated to \(S_G/I(G)^s\) if
and only if some dominating set \(U\) induces a strongly nonbipartite
graph with \(\mu^*(G[U])<s\).

If \(G\) is connected and nonbipartite, its stable depth is zero.
Its stability index is therefore one plus the minimum of
\(\mu^*(G[U])\) over the dominating sets \(U\) for which \(G[U]\) is
strongly nonbipartite, as in \cite[Theorem~5.1]{LTT}.

Suppose that \(G\) is connected and bipartite with at least one edge.
Its stable depth is one. For nonempty admissible \(U\), the candidate
\(c(G[U])+d_1(R_U)\) equals one precisely when \(G[U]\) is connected
and \(U\) dominates \(G\). For \(U=\varnothing\), the candidate is
\(d_1(G)\), which equals one precisely when \(\Ind(G)\) is disconnected
by \eqref{eq:first-power-support}. Each part of \(G\) spans a simplex in
\(\Ind(G)\), and an edge of \(\Ind(G)\) joins the two simplices exactly
when \(G\) has a pair of nonadjacent vertices in opposite parts.
Thus for a complete bipartite graph the empty set gives \(\dstab I(G)=1\).
Otherwise \eqref{eq:edge-dstab} gives one plus the minimum of
\(\mu(G[U])\) over the connected dominating induced subgraphs.
For each such subgraph \(H=G[U]\), \eqref{eq:frank} gives
\(\mu(H)=(|V(H)|-1+\varphi(H))/2\). Lam, N.\,V.~Trung, and
T.\,N.~Trung define \(\mu(H)\) by this ear-decomposition formula,
so the minimum is their \(s(G)\). With their convention \(s(G)=0\) for complete bipartite
graphs, both cases give \(\dstab I(G)=1+s(G)\) as in
\cite[Theorem~4.1]{LTT}.
A single isolated vertex has stability index one.

Finally, let \(G_1,\ldots,G_c\) be the components of \(G\).
The quantity \(b(G[U])+d_1(R_U)\) is additive, with each component
contributing at least \(b(G_i)\). Equality with \(b(G)\) thus holds
exactly when every component attains its bound. Minimizing \(\mu(G[U])\)
componentwise in \eqref{eq:edge-dstab} gives, by additivity of the \(\mu\)-number,
\[
 \dstab I(G)=1+\sum_{i=1}^{c}\bigl(\dstab I(G_i)-1\bigr).
\]
For graphs without isolated vertices, this is T.\,N.~Trung's component
formula \cite[Theorem~4.4(3)]{TrungStability}. Substituting the
ear-decomposition formula for each component gives the stability index
formula of Lam, N.\,V.~Trung, and T.\,N.~Trung \cite[Theorem~5.3]{LTT}.

\subsection{Persistence of associated primes}\label{sec:ass-persistence}

We now use Corollary~\ref{cor:monotonicity} to prove persistence at each
monomial prime.

\begin{proof}[Proof of Corollary~\ref{cor:edge-consequences}\textup{(iii)}]
Write \(I=I(G)\) and \(S=S_G\).
Fix \(P\in\operatorname{Ass}_S(S/I^s)\). Since \(I^s\) is monomial,
\(P=(x_v:v\in F)\) for some \(F\subseteq V(G)\). In the ring
\(R=\Bbbk[x_v:v\in F]\), put \(\mathfrak n=(x_v:v\in F)R\) and let \(J\)
be the \emph{monomial localization} of \(I\) at \(P\), obtained by
setting the variables outside \(F\) equal to one. In the Laurent polynomial ring \(A=R[x_v^{\pm1}:v\notin F]\)
we have \(IA=JA\), and \(P\) and \(\mathfrak n\) extend to the same
prime \(PA=\mathfrak n A\). Localizing \(S\) and extending scalars
from \(R\) to \(A\) therefore give, for every \(t\ge1\),
\[
 P\in\operatorname{Ass}_S(S/I^t)
 \quad\Longleftrightarrow\quad
 \mathfrak n\in\operatorname{Ass}_R(R/J^t).
\]
Since \(I\subseteq P\), every edge meets \(F\). Hence \(J\) is proper,
and its minimal monomial generators have degree one or two.
If there is no linear generator, \(J\) is the edge ideal of a simple
graph on \(F\). By the equivalence above, \(\depthof R/J^s=0\).
Corollary~\ref{cor:monotonicity} gives \(\depthof R/J^{s+1}=0\).

Suppose instead that a variable \(y\) is a minimal generator of \(J\).
Then \((J^{s+1}:y)=J^s\). Indeed, if a product of \(s+1\) minimal
generators divides \(yu\) for a monomial \(u\), either one of the
factors is \(y\) and the remaining \(s\) factors divide \(u\), or all
factors are prime to \(y\) and their product divides \(u\). The reverse
inclusion follows from \(y\in J\). For the standard grading,
multiplication by \(y\) thus gives an injection
\((R/J^s)(-1)\hookrightarrow R/J^{s+1}\). In both cases \(\mathfrak n\) is associated
to \(R/J^{s+1}\), which gives \(P\in\operatorname{Ass}_S(S/I^{s+1})\).
\end{proof}

\subsection{Ideals generated by quadratic monomials}\label{subsec:quadratics}

Let \(I\subseteq S=\Bbbk[x_1,\ldots,x_n]\) be generated by quadratic
monomials. Let \(G\) be the simple graph on \([n]=\{1,\ldots,n\}\) whose
edges correspond to the squarefree generators of \(I\), and put
\(L=\{v\in[n]\mid x_v^2\in I\}\). Then \(S=S_G\) and
\[
 I=I(G)+(x_v^2:v\in L).
\]
Set \(W=V(G)\setminus L\). For \(U\subseteq V(G)\), let \(b_L(U)\) be the number of
bipartite components of \(G[U]\) whose vertex sets are disjoint from \(L\).
Put \(R_{U,L}=G[W\setminus N_G[U]]\). Thus \(d_1(R_{U,L})\) is the
first-power depth of an ordinary edge ideal. We continue to compute
\(\mu(G[U])\) in the simple graph \(G[U]\).

\begin{theorem}\label{thm:quadratic-depth}
Over any field, for every \(s\ge1\),
\begin{equation}\label{eq:quadratic-depth}
 \depthof S_G/I^s
 =\min\left\{b_L(U)+d_1(R_{U,L})\;\middle|\;
 \begin{gathered}
 U\subseteq V(G),\quad \mu(G[U])\le s-1,\\
 \text{every isolated vertex of }G[U]\text{ belongs to }L
 \end{gathered}
 \right\}.
\end{equation}
In particular, the depth function of the ordinary powers of every ideal
generated by quadratic monomials is nonincreasing.
\end{theorem}

\begin{proof}
For \(\mathbf a\in\NN^{V(G)}\), form a simple graph \(P\) from
\(G^{\mathbf a}\) by joining all pairs of distinct copies of each
\(v\in L\). By Reyes and Toledo's matching criterion
\cite[Proposition~1]{RT}, \(x^{\mathbf a}\in I^s\) if and only if
\(P\) has a matching of size \(s\). An edge between two copies of
\(v\in L\) accounts for a factor \(x_v^2\) in the corresponding
product of generators. Write \(\Delta=\Delta_{\mathbf a}(I^s)\). A face of
\(\Delta\) must be an independent subset of \(W\), since inverting a
variable in \(L\), or both ends of an edge, makes \(I^s\) the unit ideal.
For \(X\in\Ind(G[W])\), let \(A_X\) be the copies of the vertices in
\(N_G(X)\). Inverting the variables of \(X\) gives one linear generator
for each neighbor, while the variables outside \(N_G[X]\) retain their edge
and square generators. The matching argument of \eqref{eq:degree-complex}
therefore gives
\[
 X\in\Delta \quad\Longleftrightarrow\quad
 |A_X|+\match(P-A_X)<s.
\]

We first prove the lower bound. Choose \(\mathbf a,F,h\) attaining the
depth in Takayama's formula, so that \(\mathbf a|_F=0\),
\(\HH_h(\lk_\Delta F;\Bbbk)\ne0\), and
\(\depthof S_G/I^s=|F|+h+1\). Apply Lemma~\ref{lem:poset-deletion}
to \(X\mapsto A_{X\cup F}\) on the nonempty faces of this link, with
target \(\{T\in\dc(P,s):A_F\subseteq T\}\). For each such \(T\), put
\(Q=P-T\) and let \(U\) be its set of labels. The condition
\(A_X\subseteq T\) means precisely that \(X\) has no neighbor in \(U\).
Thus the lower fiber is the nonempty face poset of \(\lk_B F\), where
\(B=\Ind(G[W\setminus N_G(U)])\). As in Lemma~\ref{lem:witness}, the
strict upper interval is the nonempty face poset of
\(\dc(Q,s-|T|)\). Consequently, for the same \(T\) and some \(p\ge0\),
\[
 \HH_{h-p}(\lk_B F;\Bbbk)\ne0,\qquad
 \HH_{p-1}(\dc(Q,s-|T|);\Bbbk)\ne0.
\]
If \(u\in U\setminus L\) were isolated in \(G[U]\), it would survive in
\(W\setminus N_G(U)\) with all its neighbors deleted. Since
\(a_u>0\), we also have \(u\notin F\). Hence \(u\) would be a cone
vertex of \(\lk_B F\). It follows that every isolated vertex of \(G[U]\)
belongs to \(L\) and that \(B=\Ind(R_{U,L})\).

The first nonvanishing group has now identified the remaining graph.
For the second group we must allow a label in \(L\) to have a single
isolated copy. To apply Corollary~\ref{prop:matching-homology}, let \(Q_0\) be obtained
from \(Q\) by deleting its isolated vertices. We claim that
\[
 \HH_{p-1}(\dc(Q,r);\Bbbk)\ne0
 \quad\Longrightarrow\quad \mu(Q_0)\le r-1,\quad b(Q_0)\le p.
\]
The corollary gives the claim when \(Q=Q_0\), including the empty graph.
For an isolated vertex \(v\), the deletion is \(\dc(Q-v,r)\) and the
link is \(\dc(Q-v,r-1)\), by the face inequality. If \(v\) is absent
as a face, deletion suffices. Otherwise the deletion exact sequence
gives nonvanishing for \(Q-v\) with parameters \((r,p)\) or
\((r-1,p-1)\). Induction on the number of isolated vertices proves the
claim in either case.

For each component \(H\) of \(G[U]\) with at least one edge, choose an even
set \(T_H\subseteq V(H)\) for which a minimum \(T_H\)-join has
\(\mu(H)\) edges.
The copies of the vertices of \(H\) form a connected component
\(\widehat H\) of \(Q_0\). Choose one copy of each vertex of \(T_H\)
to obtain \(\widehat T_H\), and project a minimum \(\widehat T_H\)-join
in \(\widehat H\) back to \(H\). Discard edges within a label and
retain each edge between distinct labels if its multiplicity is odd.
An edge within a label contributes two to the degree sum at that
label, so both operations preserve the degree parity at every label.
The resulting \(T_H\)-join has at most as many edges as the chosen
join in \(\widehat H\). Thus \(\mu(H)\leq\mu(\widehat H)\).
Summing over \(H\) gives
\(\mu(G[U])\leq\mu(Q_0)\), since isolated labels contribute zero
to \(\mu(G[U])\). Each bipartite component counted by
\(b_L(U)\) has at least one edge and lifts to a bipartite component of \(Q_0\).
Taking \(r=s-|T|\) in the claim gives \(\mu(G[U])\le s-1\) and
\(b_L(U)\le p\). By \eqref{eq:first-power-support},
\(d_1(R_{U,L})\le |F|+h-p+1\), proving the lower bound.

For the reverse inequality, fix a set \(U\) occurring in
\eqref{eq:quadratic-depth}. If \(U=\varnothing\), take
\(\mathbf a=\mathbf0\); then \(\Delta=\Ind(G[W])\), and the bound
follows from \eqref{eq:takayama} and \eqref{eq:first-power-support}.
Suppose \(U\ne\varnothing\). For each component \(H\) of \(G[U]\)
choose an integer \(k_H\ge\mu(H)\) so that \(\sum_H k_H=s-1\).
We choose positive multiplicities on each \(H\) giving matching number
\(k_H\). In Lemma~\ref{lem:realization} each bipartite component
contributed one suspension. Here a square generator allows us to make
a bipartite component meeting \(L\) factor-critical. Thus only the
bipartite components disjoint from \(L\) will contribute suspensions,
which explains the term \(b_L(U)\).

If \(H\) is bipartite and disjoint from \(L\), take the matching-covered
parallelization in Lemma~\ref{lem:parallel}. If \(H\) is nonbipartite,
use its factor-critical parallelization from the same lemma and add
the edges within each label in \(L\). The perfect matchings after
deleting one vertex persist, and the order is still \(2k_H+1\).

For a bipartite \(H\) meeting \(L\), we use the extra edges between
copies of a vertex in \(L\). If \(H\) is a singleton, take
\(2k_H+1\) copies of its vertex. They form a factor-critical complete
graph, also when \(k_H=0\). Otherwise start with a bipartite
matching-covered parallelization \(P_0\) of matching number \(k_H\).
Choose a copy \(z\) of a label in \(L\) and add one further copy \(z'\)
of that label. In addition to the neighbors of \(z\), the new copy is
adjacent to \(z\) itself. The resulting graph is factor-critical.
Indeed, deleting \(z'\) leaves a perfect matching of \(P_0\). If the
deleted vertex \(w\) is on the side opposite \(z\), use \(z'z\) and
a perfect matching of \(P_0-\{z,w\}\). If \(w\) is on the side of
\(z\), choose an old neighbor \(y\) of \(z\), use \(z'y\), and match
\(P_0-\{w,y\}\). Both matchings exist by the bipartite deletion
criterion in Section~\ref{sec:preliminaries}. Adding the remaining
edges within labels in \(L\) preserves factor-criticality. The graph
has order \(2k_H+1\) and matching number \(k_H\).

Let \(\mathbf a\) be the resulting multiplicity vector, extended by
zero outside \(U\). Since \(\match(P)=s-1\), the face inequality
requires \(|A_X|+\match(P-A_X)=\match(P)\), hence equality on each
component separately. By \eqref{eq:matching-types}, \(X\) has no
neighbors in a factor-critical component and has neighbors on at most
one side of each matching-covered component. For a singleton
factor-critical component the same assertion follows from
\(\dc(K_1,1)=\{\varnothing\}\).

Retain the vertices of \(R_{U,L}\) and the ends of one edge in each
matching-covered component. The latter all lie in \(W\); their induced
complex is a join of \(b_L(U)\) copies of \(S^0\). For
\(F\in\Ind(R_{U,L})\), delete the other vertices from \(\lk_\Delta F\)
as in Lemma~\ref{lem:realization}. Indeed, each such vertex \(w\) has a
neighbor in \(U\): if \(w\in U\cap W\), this follows from the condition
on isolated vertices. Its neighbors in a chosen component lie on one
side of a matching-covered component. The retained endpoint on the
opposite side can be added to every face containing \(w\); it belongs
to \(W\), lies outside \(F\), and survives all deletions. Thus the
deletions preserve reduced homology and leave
\(\lk_{\Ind(R_{U,L})}F*(S^0)^{*b_L(U)}\), with no join factors when
\(b_L(U)=0\). Choosing \(F\) to realize \(d_1(R_{U,L})\) in
\eqref{eq:first-power-support} and using \eqref{eq:takayama} at
\(\mathbf a-\one_F\) gives
\(\depthof S_G/I^s\le b_L(U)+d_1(R_{U,L})\).
This proves the formula. Its minimum is taken over a family increasing
with \(s\), and each value in that minimum is independent of \(s\).
\end{proof}

Theorem~\ref{thm:quadratic-depth} also gives a proof of persistence of
associated primes for ideals generated by quadratic monomials. In the
proof of Corollary~\ref{cor:edge-consequences}\textup{(iii)}, a proper
monomial localization with no linear generator is again generated by
quadratic monomials, so Theorem~\ref{thm:quadratic-depth} applies.
If a linear generator occurs, the same colon argument applies.
For \(I\ne0\), Reyes and Toledo deduced this persistence result from
the stronger identity \((I^{s+1}:I)=I^s\) for every \(s\geq1\)
\cite[Theorem~3 and Corollary~2]{RT}.

\begin{example}
In \(S=\Bbbk[x,y]\), let \(J=(xy)\) and \(I=(xy,x^2)\). The underlying
simple graph is a single edge in both cases. Since \(J^s\) is
principal, \(\depthof S/J^s=1\) for all \(s\ge1\). For \(I\), we
have \(L=\{x\}\), so \(U=\{x\}\) satisfies the conditions in
\eqref{eq:quadratic-depth} for \(s=1\). Since \(b_L(U)=0\) and
\(R_{U,L}=\varnothing\), the same set gives \(\depthof S/I^s=0\)
for all \(s\ge1\). Indeed,
\(x^sy^{s-1}\) represents a nonzero socle element modulo
\(I^s=x^s(x,y)^s\).
\end{example}

\subsection{Fully whiskered graphs}\label{sec:whiskering}

Let \(G\) have \(n\) vertices. Write \(G^+\) for the \emph{fully whiskered graph} obtained by
attaching one new leaf to each vertex of \(G\), and let \(S^+\) be
its vertex ring.
Herzog, Hibi, and Qureshi showed that
\(d_s(G^+)\leq n-s+1\) for a connected base graph
and \(1\leq s\leq n\) \cite[Theorem~2.2]{HHQ}. The depth formula
for \(G^+\) depends only on the \(\mu\)-numbers of induced subgraphs of \(G\)
and the numbers of their bipartite components.

Attaching a leaf to a graph increases its \(\mu\)-number by one. Indeed, let \(H'\) be obtained
from \(H\) by adding a leaf \(w\) with incident edge \(e\). The parity
at \(w\) determines whether \(e\) belongs to a join with prescribed
odd-degree vertices. Once the status of \(e\) is fixed, two edge sets
have the same odd-degree vertices precisely when their restrictions
to \(H\) do. Thus the minimum joins of \(H'\) are exactly \(J\) and
\(J\cup\{e\}\) as \(J\) ranges over the minimum joins of \(H\), giving
\(\mu(H')=\mu(H)+1\).

\begin{corollary}\label{cor:whiskering}
For every \(s\geq1\),
\[
 \depthof S^+/I(G^+)^s
 =n-\max\bigl\{\,|U|-b(G[U])\bigm| U\text{ is admissible at }s\text{ in }G\,\bigr\}.
\]
In particular \(\dstab I(G^+)=\mu(G)+1\).
\end{corollary}

\begin{proof}
In an admissible set of \(G^+\) let \(A\) be the original vertices
and let \(B\subseteq A\) index the selected leaves. An isolated
vertex of \(G[A]\) has its leaf selected. The induced graph has
\(b(G[A])\) bipartite components. Its \(\mu\)-number is
\(\mu(G[A])+|B|\), since each selected leaf contributes one.

On deleting the closed neighborhood of the candidate in \(G^+\),
the remaining original vertices are \(V(G)\setminus N_G[A]\),
with their leaves. The leaves at \(N_G[A]\setminus A\) are
isolated. By Villarreal's theorem \cite{Villarreal}
\cite[Corollary~3.6]{FranciscoHa}, a fully whiskered graph is
Cohen--Macaulay. Its first-power depth is the number of original
vertices. Adding the isolated leaves gives
first-power depth \(n-|A|\) for the remaining graph. Thus the
candidate has value \(b(G[A])+n-|A|\).
Removing the isolated vertices of \(G[A]\) and omitting all selected
leaves preserves the candidate value without increasing the
\(\mu\)-number of the induced subgraph. Conversely, any
admissible set on the right is available in \(G^+\) using just its
original vertices. Formula~\eqref{eq:edge-depth} gives the result.

On each nontrivial bipartite component \(H\) of \(G\), the largest
possible contribution to \(|U|-b(G[U])\) is \(|V(H)|-1\), attained
only by taking the whole component. On a nonbipartite component
the largest contribution is \(|V(H)|\), again requiring the whole
component. Isolated vertices contribute zero. Thus the maximum
first reaches \(n-b(G)\) when \(s=\mu(G)+1\).
\end{proof}

For a forest \(G\) with \(c\) connected components,
Corollary~\ref{cor:whiskering} gives the depth at every power,
\[
 d_s(G^+)=\max\{c,n-s+1\}\qquad(s\geq1).
\]
Herzog, Hibi, and Qureshi anticipated this formula in the paragraph
following Corollary~2.6 of \cite{HHQ}. Indeed, the symmetric
difference of two joins with the same terminal set has even degree at
every vertex. Every nonempty edge set in a forest has a vertex of
degree one, so each join in a forest is unique for its terminal set.
In particular, the full edge set of each induced subforest \(G[U]\)
is a minimum join, giving
\(\mu(G[U])=|E(G[U])|=|U|-b(G[U])\).
A tree component with \(e\) edges has an induced subtree with any prescribed number
of edges between \(1\) and \(e\), obtained by successively deleting
leaves. Taking no vertices gives zero. Choosing independently in
each component realizes every edge count from \(0\) to \(n-c\) with
no isolated vertices in \(G[U]\). The maximum in
Corollary~\ref{cor:whiskering} is therefore \(\min\{s-1,n-c\}\).
For \(c=1\) this recovers the depth formula for fully whiskered trees
\cite[Corollary~2.6]{HHQ}\cite[Theorem~1.1]{NTV}.

For base graphs with cycles, Herzog, Hibi, and Qureshi observed that
their upper bound is first strict at the second power for \(C_3\)
and at the third power for \(C_4\) \cite[Section~2]{HHQ}. For a
connected base graph containing a cycle, the girth determines the
first such exponent.

\begin{corollary}\label{cor:whisker-girth}
Let \(G\) be connected with \(n\) vertices and finite girth \(g\).
Put \(k=\lfloor g/2\rfloor\). Then
\[
 d_s(G^+)=n-s+1\quad(1\leq s\leq k),
 \qquad d_{k+1}(G^+)<n-k .
\]
Thus \(\lfloor g/2\rfloor+1\) is the first exponent at which the
Herzog--Hibi--Qureshi bound is strict.
\end{corollary}

\begin{proof}
For \(s\leq k\), any connected component \(H\) of an admissible
\(G[U]\) has \(|V(H)|\leq 2\mu(H)+1\leq 2s-1<g\)
by \eqref{eq:order-bound}. Therefore \(G[U]\) is a forest, and
\(|U|-b(G[U])=\mu(G[U])=|E(G[U])|\). The largest such value is
\(s-1\), attained by taking \(s\) consecutive vertices on a shortest
cycle for \(s\geq2\), or \(U=\varnothing\) for \(s=1\).
A shortest cycle has no chord, so its full vertex set induces
\(C_g\). The single-ear decomposition gives \(\mu(C_g)=k\)
by \eqref{eq:frank}, and \(g-b(C_g)>k\). The entire cycle is thus
admissible at \(s=k+1\) and gives the strict inequality.
\end{proof}

For \(G=C_{2k}\), \(k\geq2\), the full vertex set attains the stable
depth at \(s=k+1\). Thus \(d_k(G^+)=k+1\) and \(d_{k+1}(G^+)=1\).
The depth drops by \(k\) in this step, so the drop between consecutive
powers can be arbitrarily large even for connected bipartite
Cohen--Macaulay graphs.

\section{Depths of powers of complementary edge ideals}\label{sec:complementary}

In this section, we prove Theorem~\ref{thm:complementary}.
For a connected graph \(G\), Lemma~\ref{lem:replication} relates the
multigraded Betti numbers of \(C(G)^q\) to the diagonal Betti numbers
of \(C(P)^q\) as \(P\) ranges over the positive parallelizations of \(G\).
The nonvanishing criterion of Section~\ref{sec:secants} then gives the
largest homological degree in which a Betti number occurs. We pass to
arbitrary graphs using the product formula \eqref{eq:products} for the
Betti series of the connected components.

Throughout this section, let \(G\) be a graph on \(n\) vertices with
at least one edge. Write \(p_G(q)=\pd_{S_G} C(G)^q\), with \(p_G(0)=0\).

\subsection{The connected case}

Suppose that \(G\) is connected and \(q\geq1\).
Each minimal monomial generator of \(C(G)^q\) has exponent at most \(q\) in every variable.
If \(\gamma_v>q\), lowering its \(v\)-coordinate by one leaves
divisibility by the generators unchanged. Hence
\(\Ku_\gamma(C(G)^q)\) is void or a cone on \(v\). A nonzero Betti
number therefore has multidegree \(\gamma=q\one-\mathbf b\) with
\(\mathbf b\geq0\). By linearity of the resolution, its homological
degree is \(|\gamma|-q(n-2)=2q-|\mathbf b|\). This also holds for
\(G=K_2\), since the unit ideal is free in degree zero. Write
\begin{equation}\label{eq:reflected}
 B_q(\mathbf b)=\beta_{2q-|\mathbf b|,\,q\one-\mathbf b}(C(G)^q),
 \qquad \mathbf b\geq0,
\end{equation}
taking it to be zero for negative indices or multidegree coordinates.

\begin{lemma}\label{lem:replication}
Let \(G\) be connected with at least one edge. For \(q\geq1\) and
\(\mathbf a\in\NN^{V(G)}\),
\begin{equation}\label{eq:replication}
 D_q(G^{\one+\mathbf a})=
 \sum_{\mathbf0\leq\mathbf b\leq\mathbf a}
 \binom{\mathbf a}{\mathbf b}B_q(\mathbf b),
\end{equation}
where \(\binom{\mathbf a}{\mathbf b}=\prod_v\binom{a_v}{b_v}\).
\end{lemma}

\begin{proof}
Put \(P=G^{\one+\mathbf a}\) and choose one representative of each label
to form \(W_0\). Group the faces of \(\Sigma_q(P)\) by their set \(J\)
of vertices outside \(W_0\), and let \(b_v\) count the copies of \(v\)
in \(J\). On \(W_0\cup J\) the induced graph is \(G^{\one+\mathbf b}\),
and the matching criterion gives
\(\Sigma_q(P)[W_0\cup J]=\Sigma_q(G^{\one+\mathbf b})\).
Taking the link of \(J\) in this restriction and applying
\eqref{eq:koszul-link}, we see that the sets \(X\subseteq W_0\) with
\(J\cup X\in\Sigma_q(P)\) are the faces of
\(\Ku_{q\one-\mathbf b}(C(G)^q)\).

Give each face \(F\) the sign \((-1)^{|F|}\). By
Lemma~\ref{lem:secant-koszul}, the signed sum over \(\Sigma_q(P)\) is
\(D_q(P)\), since its reduced homology is concentrated in degree
\(2q-1\). For fixed \(J\), linearity of the resolution and
\eqref{eq:koszul} give
\[
 \sum_{\substack{X\subseteq W_0\\J\cup X\in\Sigma_q(P)}}
 (-1)^{|J|+|X|}
 =(-1)^{|\mathbf b|}(-1)^{2q-|\mathbf b|}B_q(\mathbf b)
 =B_q(\mathbf b).
\]
There are \(\binom{\mathbf a}{\mathbf b}\) choices of \(J\) with these
counts. Summing over \(\mathbf b\) gives \eqref{eq:replication}.
\end{proof}

Since the coefficients in \eqref{eq:replication} are positive integers,
\[
 D_q(G^{\one+\mathbf a})>0
 \quad\Longleftrightarrow\quad
 B_q(\mathbf b)>0\text{ for some }\ \mathbf0\leq\mathbf b\leq\mathbf a .
\]
Let \(m_q\) be the smallest order of a positive parallelization
with \(D_q>0\). For each \(\mathbf b\) with \(B_q(\mathbf b)>0\), we
may take \(\mathbf a=\mathbf b\). Hence
\begin{equation}\label{eq:minimal-order-pd}
 m_q-n=\min\{|\mathbf b|:B_q(\mathbf b)>0\}=2q-p_G(q).
\end{equation}

To compute \(m_q\), put \(\delta=b(G)\). Theorem~\ref{thm:secant} and
Corollary~\ref{cor:fixed-order} show that a positive
parallelization of order \(m\) with \(D_q>0\) exists precisely when
\[
 m\geq n,\qquad
 q\leq m-1-\max\left\{\mu(G),
                    \left\lceil\frac{m-1+\delta}{2}\right\rceil\right\}.
\]
The second inequality is equivalent to
\(m\geq q+1+\mu(G)\) and \(m\geq 2q+1+\delta\). Thus
\[
 m_q=\max\{n,\ q+1+\mu(G),\ 2q+1+\delta\}.
\]
Substitution in \eqref{eq:minimal-order-pd} gives the connected formula
\begin{equation}\label{eq:connected-pd}
 p_G(q)=\min\{2q,\ q+n-1-\mu(G),\ n-1-\delta\}.
\end{equation}
This includes \(G=K_2\), for which \(C(G)=S_G\).

\subsection{Arbitrary graphs and consequences}

We now remove the connectedness assumption. Let \(Z\) be the set of
isolated vertices of \(G\) and put \(G'=G-Z\).
Each complementary generator has a factor \(x_Z\), so
\[
 C(G)^q=x_Z^q C(G')^q S_G .
\]
Thus \(p_G(q)=p_{G'}(q)\) by monomial shifting and polynomial
extension. We have \(\mu(G')=\mu(G)\) and
\(b(G')=b(G)-|Z|\), since the isolated vertices contribute
zero to \(\mu(G)\) and one each to \(b(G)\).
Write \(G_1,\ldots,G_k\) for the components of \(G'\).
Set
\[
 \rho_i=|V(G_i)|-1-\mu(G_i),\qquad
 P_i=|V(G_i)|-1-b(G_i).
\]
By \eqref{eq:order-bound}, \(2\rho_i\leq P_i\). Thus
\eqref{eq:connected-pd} gives \(\rho_i\) increments of size two,
followed by \(P_i-2\rho_i\) increments of size one, and then zeros.
By Proposition~\ref{prop:components}, the largest \(u\)-degree
of \([t^q]\mathcal B_{G'}(t,u)\) is the maximum of
\[
 j+\sum_{i=1}^k p_{G_i}(q_i)
 \qquad\text{over } 0\leq j\leq k-1,\quad j+\sum_i q_i=q.
\]
The factor \((1+tu)^{k-1}\) in \eqref{eq:products} supplies \(k-1\)
additional increments of size one, since choosing \(tu\) in any factor
raises both the exponent and the homological degree by one.
The maximum is the sum of the \(q\) largest increments. Since each list
is nonincreasing, choosing earlier entries in case of ties realizes
this sum by initial segments of the lists. In total there are \(\rho\) twos and
\(P-2\rho\) ones, where
\begin{equation}\label{eq:comp-increments}
 \rho=\sum_i\rho_i=n-c(G)-\mu(G),\qquad
 P=\sum_i P_i+k-1=n-1-b(G).
\end{equation}
Thus, including \(q=0\),
\begin{equation}\label{eq:comp-pd}
 \pd_{S_G} C(G)^q
 =\min\{2q,\ q+n-c(G)-\mu(G),\ n-1-b(G)\}.
\end{equation}
For \(n\geq3\) and \(q\geq1\), \(C(G)^q\) is a nonzero proper
ideal. Its minimal free resolution gives
\(\pd_{S_G}(S_G/C(G)^q)=1+\pd_{S_G}C(G)^q\). Hence
Auslander--Buchsbaum gives
\(\depthof S_G/C(G)^q=n-1-\pd_{S_G}C(G)^q\).
Applying this to \eqref{eq:comp-pd} proves \eqref{eq:comp-depth}.

By \eqref{eq:comp-increments}, the projective dimension first
attains its stable value at \(q=P-\rho\) among \(q\geq0\).
Since \(\dstab C(G)\) is positive, it equals
\(\max\{1,P-\rho\}\). This proves \eqref{eq:comp-dstab} and
completes the proof of Theorem~\ref{thm:complementary}.

We now relate the first exponent at which \(U\) becomes admissible
in \eqref{eq:edge-depth} to the last exponent at which a diagonal
Betti number occurs for a power of \(C(G[U])\).

\begin{corollary}\label{cor:transfer}
Let \(Q=G[U]\) be nonempty without isolated vertices and let \(s_U\)
be the first exponent for which \(U\) is admissible. Let \(\eta(Q)\)
be the largest \(q\geq0\) for which \(C(Q)^q\) has a nonzero Betti
number in multidegree \(q\one\). Then
\[
               s_U+\eta(Q)=|U|.
\]
If \(|U|\geq3\), then
\begin{equation}\label{eq:transfer}
               s_U=\dstab C(Q)+b(Q)+2-c(Q).
\end{equation}
\end{corollary}

\begin{proof}
The first equality follows from \eqref{eq:last-diagonal} and
\(s_U=1+\mu(Q)\). If \(|U|\geq3\), then \(P=|U|-1-b(Q)\geq1\),
since \(Q\) has no isolated vertices. By \eqref{eq:comp-increments},
\(P-\rho\geq P/2>0\). Equation~\eqref{eq:comp-dstab} now gives
\eqref{eq:transfer}.
\end{proof}

By \eqref{eq:comp-increments}, the depth of \(S_G/C(G)^q\) drops by
at most two from one power to the next. For edge ideals of fully
whiskered even cycles, Section~\ref{sec:whiskering} shows that a
single drop can be arbitrarily large.

\section*{Declaration of generative AI use}
OpenAI's ChatGPT was used to assist in developing mathematical arguments
and proofs, searching the literature, drafting and revising parts of the
manuscript, and preparing the \TeX{} source. The authors take full
responsibility for the mathematical results, proofs, references, and
final text.

\end{document}